\documentclass{article}

\usepackage{arxiv}

\usepackage[utf8]{inputenc} 
\usepackage[T1]{fontenc}    
\usepackage{hyperref}       
\usepackage{url}            
\usepackage{booktabs}       
\usepackage{amsfonts}       
\usepackage{nicefrac}       
\usepackage{microtype}      
\usepackage{graphicx}
\usepackage[numbers,sort]{natbib}
\usepackage{doi}
\usepackage{float}
\usepackage{caption}
\usepackage{subcaption}
\usepackage{xcolor}
\usepackage{amsmath}
\usepackage{amssymb}
\usepackage{multirow}
\usepackage{siunitx}
\usepackage{algpseudocode}

\newcommand{\define}[4]{$#1=#1(#2):#3\mapsto#4$}

\title{A polynomial-corrected shifted boundary method for fully nonlinear wave-structure interaction simulations on non-conformal spectral elements}

\author{ \href{https://orcid.org/0000-0001-6698-2623}{\includegraphics[scale=0.06]{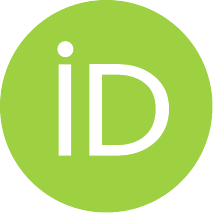}\hspace{1mm}Jens Visbech} \\
	Department of Applied Mathematics and Computer Science\\
	Technical University of Denmark\\
	2800, Kgs. Lyngby \\
	\texttt{jvis@dtu.dk} \\
	\And
	\href{https://orcid.org/0000-0001-8626-1575}{\includegraphics[scale=0.06]{Figures/orcid.pdf}\hspace{1mm}Allan P. Engsig-Karup} \\
	Department of Applied Mathematics and Computer Science\\
	Technical University of Denmark\\
	2800, Kgs. Lyngby \\
	\texttt{apek@dtu.dk} \\
	\And
	\href{https://orcid.org/0000-0002-7263-442X}{\includegraphics[scale=0.06]{Figures/orcid.pdf}\hspace{1mm}Harry B. Bingham} \\
	Department of Civil \& Mechanical Engineering\\
	Technical University of Denmark\\
	2800, Kgs. Lyngby \\
	\texttt{hbbi@dtu.dk} \\
    \And
	\href{https://orcid.org/0000-0002-1679-7339}{\includegraphics[scale=0.06]{Figures/orcid.pdf}\hspace{1mm}Mario Ricchiuto} \\
    INRIA, Univ. Bordeaux, CNRS, Bordeaux INP, IMB, UMR 5251, \\200 Avenue de la Vieille Tour, 33405 Talence cedex, France\\
	\texttt{mario.ricchiuto@inria.fr} \\
}

\renewcommand{\headeright}{Visbech et al. (2026)}
\renewcommand{\shorttitle}{An \textit{arXiv} Preprint}

\hypersetup{
pdftitle={A polynomial-corrected shifted boundary method for fully nonlinear wave-structure interaction simulations on non-conformal spectral elements},
pdfsubject={Unfitted high-order methods for fully nonlinear wave-structure interaction},
pdfauthor={Jens Visbech, Allan P. Engsig-Karup, Harry B. Bingham, Mario Ricchiuto},
pdfkeywords={High-order method, Shifted boundary method, Polynomial correction, Unfitted method, Fully nonlinear potential flow, Wave-structure interaction, Non-conformal elements, Spectral element method},
}

\begin{document}

\maketitle

\begin{abstract}
\vspace{-1mm}
	We present a high-order unfitted computational framework for fully nonlinear potential flow to simulate wave-structure interactions. The model employs a polynomial-corrected shifted boundary approximation on unfitted spectral elements. Here, the free surface, bathymetry, and fixed or forced, fully or partially submerged structures are embedded onto a simple Cartesian background mesh. This is done without remeshing as the free surface deforms and the structures move. In addition to the inclusion of structures, we present three methodological extensions: i) non-conformal local mesh refinement via a Nitsche-mortaring method, enabling efficient resolution of geometric features across different length scales; ii) element selection for the unfitted domain based on a volume fraction criterion, for which we investigate the favorable choice for high-order basis functions; and iii) smooth force computations through a Lagrangian acceleration potential, reducing spurious force oscillations as elements are switched on and off due to moving structures. The model is verified and validated through a series of numerical experiments, including convergence studies on non-conformal meshes, force computations on a forced cylinder in an infinite domain, solitary wave interaction with a fixed, fully submerged cylinder, nonlinear forces on a submerged cylinder undergoing large-amplitude motions, regular and irregular wave generation by a moving piston, including the shoaling of irregular waves on a beach, and nonlinear forces on a surface-piercing barge in forced heave. Overall, good agreement is obtained with analytical, semi-analytical, numerical, and experimental reference results. 
\end{abstract}


\section{Introduction}\label{sec:introduction}

When researching, designing, and developing offshore structures, the study of wave-structure interaction (WSI) is pivotal. Applications include foundations for floating offshore wind turbines (FOWTs) \cite{edwards2023evolution}, wave energy converters (WECs) \cite{aderinto2018ocean}, and more. Such studies can be conducted either at full scale in the ocean or at model scale in a laboratory environment. However, this approach is often material- and labor-intensive when many configurations need to be tested. As a supplement, or even a complete substitute, to this, computational models can be employed to numerically approximate a set of governing equations that describe the fluid physics; see, e.g., the review of numerical hydrodynamic wave models for WEC simulation in \cite{davidson2020efficient} or a recent comparative study of FOWT simulation models \cite{yu2025modelling}.

Building such a numerical model for WSI simulations is problem-dependent. Some structures require a very detailed physical description of the fluid flow. This can be adequately resolved by the well-known Navier-Stokes (NS) equations. However, approximating and simulating those equations is computationally expensive \cite{windt2018high,ransley2019blind}, so it can be beneficial to make certain assumptions about the flow. For many offshore WSI problems, where viscous effects are small compared with inertia and gravity, it is reasonable to assume that the fluid flow is incompressible, inviscid, and irrotational. With that, we reduce the NS equations to fully nonlinear potential flow (FNPF) theory, which consists of two coupled kinematic and dynamic free-surface equations linked to a Laplace problem. In the recent CCP-WSI comparison study \cite{ransley2019blind}, FNPF modeling was 1-2 orders of magnitude faster than CFD models. Furthermore, the FNPF regime has been used to describe nonlinear wave motion and WSI for decades \cite{evans1987report, tsai1996computation, davidson2020efficient} and will be considered as the governing equations in this work. 

Next, we consider which numerical method to use to model FNPF for WSI. Traditionally, and to this day, the boundary element method (BEM) (both low- and high-order versions) is used \cite{longuethiggins1976deformation,hess1967calculation, grilli1990corner, liu2001computations, harris2022nonlinear, coslovich2021added}. In particular, the high-order variants (not only related to BEM-type discretizations) have proven to be both essential for long-time integration \cite{kreiss1972comparison} and cost-efficient compared with low-order variants; see, e.g., the analyses in \cite{engsigkarup2016stabilised, minniti2025high, visbech2026high}. The selling point of BEM-type approaches is geometric flexibility, as the Laplace problem is recast, through Green's second identity, into a boundary-integral equation of one lower spatial dimensionality. With this, only the boundaries are meshed using panels/elements very efficiently, and the solution variables (velocities, pressures, etc.) are represented on these. The main drawback is the resulting dense linear system of equations, which must be solved for the Laplace problem at each time step/stage. Techniques that provide near-linear asymptotic scaling, such as the fast multipole method \cite{greengard1987fast}, address the problem of efficient scaling.
 
To circumvent the dense-operator issue in BEM formulations, one can also turn to methods that discretize the entire fluid domain. In the context of FNPF for WSI, we mention both early and recent works on the finite difference method (FDM) \cite{bingham2007accuracy, engsigkarup2009efficient, xu2023high}, the harmonic polynomial cell (HPC) method \cite{shao2014harmonic,tong2024adaptive}, the finite element method (FEM) \cite{wu1994finite, song2026arbitrary}, and the spectral element method (SEM) \cite{engsigkarup2016stabilised, engsigkarup2019mixed, eskilsson2025co, visbech2025fnpf}. All of these methods will yield a much larger linear system than BEM-based methods, yet the resulting system is sparse and can be solved efficiently using preconditioned iterative methods \cite{engsigkarup2009efficient, engsigkarup2021efficient}.

\subsection{Immersed/embedded/unfitted boundary methods}
Traditionally, the aforementioned volume-based methods operate on a conformal, or boundary-fitted, mesh. That is, the mesh is constructed to conform to the domain's different geometric features, which can pose several challenges. For example, if curvature is present, a curvilinear mesh and high-order quadrature rules are needed, or if the domain is time-dependent, one needs to re-mesh or update the mesh periodically, leading to a computational bottleneck. One way to work around this is to consider the broad class of immersed/embedded/unfitted boundary methods, in which the domain geometry and mesh generation are completely decoupled. Within these methods, a simple (often structured Cartesian) mesh is built, and the geometry is placed on top of it and can be moved freely. 

The original work is due to Peskin \cite{peskin1972flow}, who introduced the concept leading to the immersed boundary method (IBM). From the original work to this day, the list of immersed/embedded/unfitted method variants has been continuously growing and is too vast to recite. For this work, we focus on the shifted boundary method (SBM) proposed by Main and Scovazzi \cite{main2018shifted_part1, main2018shifted_part2} with the FEM for boundary value problems. The SBM was partly motivated by the goal of mitigating the \textit{small-cut-cell} problem, which arises in cut-type discretizations \cite{burman2015cutfem}. This problem may lead to ill-conditioning, instability, and the need for small time steps, among other issues. Stabilization techniques are well studied; see, e.g., \cite{birke2023dod, berger2024new} and the references therein. By using only whole (uncut) elements, the SBM circumvents this cutting procedure and its related problem. The SBM then solves the governing equations weakly, typically using some penalty formulation \cite{nitsche1971variationsprinzip, aubin1970approximation}, on an unfitted \textit{surrogate} domain rather than the actual \textit{true} domain. Here, boundary conditions are imposed by performing a \textit{shift} of the boundary data using a unique mapping and Taylor series expansions. Applied consistently, the optimal convergence rates can be preserved, even for high-order expansions of the basis functions \cite{atallah2022high}. The SBM literature is vast, so we cite here only several key contributions \cite{main2018shifted_part1, main2018shifted_part2, song2018shifted, nouveau2019high, colomes2021weighted, atallah2022high}.

\subsection{Unfitted approaches to wave-structure interaction}

In the following, we review some work on unfitted WSI in three parts, namely i) IBM-based CFD approaches, ii) SBM-based approaches, and iii) unfitted FNPF-based approaches.

\textit{IBM-based CFD WSI}: Within computational fluid dynamics (CFD), where the NS equations are solved, the IBM and related Cartesian-grid techniques are well established for simulating flows around complex and moving geometries; see, e.g., the review in \cite{mittal2005immersed}. For WSI, the structure is typically immersed into a fixed background grid, whereas the free surface is captured by an interface-capturing technique, such as the volume-of-fluid (VOF) \cite{hirt1981volume} or the level-set method. To name a few, a sharp-interface immersed boundary method was combined with a level-set/ghost-fluid treatment of the free surface in \cite{yang2009sharp}, covering problems ranging from water entry and exit to ship hydrodynamics. Similarly, a curvilinear immersed boundary method was coupled with a level-set method in \cite{calderer2014level} to simulate floating structures interacting with air/water flows, including breaking waves. Moreover, \cite{bihs2016new} solves the NS equations on a fixed Cartesian grid using a level-set method for the free surface, with applications to, e.g., wave forces on vertical cylinders.

\textit{SBM-based WSI}: Despite the growing SBM literature, only a few works explicitly target WSI. Recently, the linear potential flow problem of estimating hydrodynamic coefficients (added mass and damping) of floating structures in the frequency domain was solved in \cite{modderman2025application} using the lower-order SBM, CutFEM \cite{burman2015cutfem}, and the aggregated unfitted finite element method (AgFEM) \cite{badia2018aggregated}, with extensions to the weighted SBM (WSBM) \cite{colomes2021weighted} given in \cite{modderman2026unfitted}.

\textit{Unfitted FNPF-based WSI}: Building on the high-order FDM for FNPF in \cite{bingham2007accuracy, engsigkarup2009efficient}, an IBM approach was used to model WSI in \cite{kontos2016robust, hicks2020development}, e.g., using a heaving wedge-shaped wavemaker to generate nonlinear waves \cite{hicks2021nonlinear}. This was later extended in \cite{xu2023high} to fully nonlinear WSI in a finite non-transformed domain. The HPC method \cite{shao2014harmonic} has also been combined with the IBM, e.g., in \cite{robaux2021development}, where a numerical wave tank for nonlinear WSI was developed and validated, and in \cite{tong2021adaptive,tong2024adaptive}, where an adaptive octree-based HPC method was used for fully nonlinear WSI. A partially unfitted approach is to use overlapping grids (OG), in which the domain and the structures have individual boundary-fitted meshes that overlap and are unfitted to each other \cite{chesshire1990composite}. This concept has been combined with the FDM to present preliminary FNPF-based WSI results \cite{amini2019nonlinear}. Combining both the IBM and OG methodologies with the HPC method, \cite{hanssen2021potential} simulated nonlinear wave-making and surface-piercing WSI.

As in \cite{visbech2026high}, we emphasize the sparsity in the literature on high-order unfitted FNPF models for WSI. FNPF-based WSI pose time-dependent problems, with multiple curved, complex boundaries (free surface, bathymetry, structures, etc.) that move and deform over time, making them well-suited to unfitted discretizations. Yet, the literature review above indicates that this is a relatively underexplored research topic. In particular, to the authors' knowledge, the SBM has not yet been applied to FNPF-based interactions with fully or partially submerged structures, beyond the preliminary results reported by the authors in \cite{visbech2024high, visbech2026recent}. Motivated by this, we extend the high-order polynomial-corrected SBM approach to fully nonlinear WSI, as outlined in the following.

\subsection{Paper contribution}

This paper extends the high-order unfitted wave model in \cite{visbech2026high} from pure wave propagation to fully nonlinear wave-structure interaction. The model is built on a polynomial-corrected shifted boundary approximation on unfitted spectral elements, where all boundaries (the moving and deforming free surface, the bathymetry, and fixed or forced, fully or partially submerged structures) are embedded onto a simple Cartesian background mesh without the need for re-meshing. Besides the inclusion of structures, the paper presents the following methodological extensions to the previous work in \cite{visbech2024high, visbech2025spectral, visbech2026recent, visbech2026high}:
\begin{itemize}
    \item[i)] \textit{Non-conformal local mesh refinement}: Structured, non-conformal element interfaces are coupled weakly through a Nitsche-mortaring method. This allows for local $h$-refinement towards structures and other geometric features of different length scales, while preserving the high-order convergence of the scheme. Moreover, the mortaring work is completely independent of the treatment of the shifted boundary.

    \item[ii)] \textit{Optimal element selection}: The unfitted computational domain is constructed using a volume fraction criterion, $\lambda$, which allows elements that intersect the true boundary to be included. We investigate the choice of $\lambda$ for high-order basis functions in terms of convergence and error levels numerically, and find that while $\lambda \approx 0.5$ is favorable for structure boundaries, $\lambda = 0$ is preferred for the free surface for reasons of numerical stability.

    \item[iii)] \textit{Smooth force computations}: The pressure, and thereby the forces, on moving structures are obtained from a Lagrangian acceleration potential, i.e., by solving an additional Laplace problem with the same discrete operator, rather than by finite differences in time. This reduces spurious force oscillations arising from elements being switched on and off as the structures move through the mesh. 
\end{itemize}

The model is verified and validated through a series of numerical experiments of increasing complexity. These include: i) convergence studies on non-conformal meshes, ii) optimal element selection and force computations for a forced cylinder in an infinite domain, iii) solitary wave interactions with a fixed, fully submerged cylinder compared with experiments, iv) nonlinear forces on a fully submerged cylinder undergoing large-amplitude forced motions, v) regular and irregular wave generation by a moving wave piston, including the shoaling of irregular waves on a beach compared with experiments, and vi) nonlinear forces on a surface-piercing barge in forced heave compared with numerical and experimental results. 

\subsection{Outline}

Following this section's introduction, we present the mathematical model in Section \ref{sec:math_model} and outline the main governing equations, i.e., the two nonlinear free-surface equations coupled with the fluid-domain Laplace problem, as well as the force computations through a Lagrangian acceleration potential. Hereafter, in Section \ref{sec:numerical_dis}, we present the main numerical discretization techniques, including the shifted boundary method, element selection for the unfitted domain, non-conforming element interfaces via Nitsche mortaring, and the evaluation and integration on the true boundary. Then, in Section \ref{sec:results}, we present numerical verification and validation results to demonstrate the validity of the proposed model, with additional material reported in the appendix. Finally, in Section \ref{sec:conclusion}, we summarize and conclude the paper.
\section{Mathematical model}\label{sec:math_model}

\begin{figure}[ht]
    \centering
    \includegraphics[scale = 0.9]{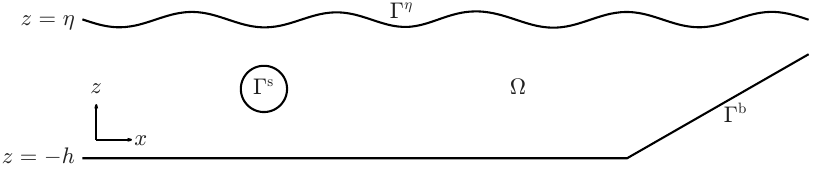}
    \caption{Illustration of the fluid domain, $\Omega$, and its boundaries (except $\Gamma^{\text{w}}$).}
    \label{fig:fluid_domain}
\end{figure}

In two spatial dimensions (2D) spanned by the $xz$-plane, we consider the fluid domain $\Omega \subset \mathbb{R}^2$ for $t \in \mathcal{T} = [0,\infty)$. This domain is subject to various boundaries that are curved, moving, and deforming (i.e., highly time-dependent). That includes the free surface, $\Gamma^{\eta}$, at $z = \eta$, where \define{\eta}{x,t}{\Gamma^{\eta} \times \mathcal{T}}{\mathbb{R}} is the free-surface elevation measured from the still water level, $z = 0$. Moreover, we have the bathymetry, $\Gamma^{\text{b}}$, at $z = -h$, where \define{h}{x}{\Gamma^{\text{b}}}{\mathbb{R}} is the still water depth. At the left and right vertical ends of $\Omega$, we have wall boundaries, $\Gamma^{\text{w}}$. Lastly, we have the structure (or body) boundary, $\Gamma^{\text{s}}$, which, in this work, can be fully submerged or partially submerged (i.e., surface-piercing). A conceptualization of the domain is shown in Figure \ref{fig:fluid_domain}.

\subsection{Governing equations}

We adopt a potential flow setting, assuming the fluid is incompressible, inviscid, and irrotational. With this, we can express the fluid velocities, $\boldsymbol{u} = (u,w) = (u(x,z,t),w(x,z,t)) : \Omega \times \mathcal{T} \mapsto \mathbb{R}^2$, as the gradients of a scalar velocity potential, $\boldsymbol{u} = \boldsymbol{\nabla} \phi$, with \define{\phi}{x,z,t}{\Omega \times \mathcal{T}}{\mathbb{R}} where $\boldsymbol{\nabla} = (\partial_x, \partial_z)$ is the gradient operator on $\Omega$. We seek to find $\phi \in C^2(\Omega)$ by solving the Laplace problem as
\begin{subequations}
\label{eq:Laplace_strong}
\begin{align}
    \boldsymbol{\nabla}^2 \phi  &= 0, \quad \text{in} \quad \Omega, \\
    \phi &= \phi_{\eta}, \quad \text{on} \quad \Gamma^{\eta}, \\
    \boldsymbol{\nabla} \phi \cdot \boldsymbol{n} &= q_i, \quad \text{on} \quad \Gamma^{i}, \quad \text{for} \quad i\in \{\text{b},\text{w},\text{s}\},
\end{align}
\end{subequations}
where $\boldsymbol{n} = (n_x,n_z) = (n_x(x,z,t),n_z(x,z,t)): \Gamma \mapsto \mathbb{R}^2$ is the outward-pointing normal vector to any boundary segment. To accompany the normal, we also define its associated tangent, $\boldsymbol{t} = (t_x,t_z) = (t_x(x,z,t),t_z(x,z,t)): \Gamma \mapsto \mathbb{R}^2$. Moreover, $q_i$ is the normal velocity of the boundary, i.e., $q_i = 0$ for static boundaries, whereas, e.g., $q_{\text{s}} = \mathbf{v} \cdot \boldsymbol{n}$ for a structure moving with velocity $\mathbf{v}$ (see Section \ref{sec:forces}). We emphasize the subscript notation of $\eta$, which is used to denote variables defined in $\Omega$ but evaluated on $\Gamma^{\eta}$, e.g., the free-surface velocity potential, \define{\phi_{\eta}}{x,t}{\Gamma^{\eta} \times \mathcal{T}}{\mathbb{R}}, as $\phi_{\eta} = \phi|_{z=\eta}$, and the vertical free-surface velocity, \define{w_{\eta}}{x,t}{\Gamma^{\eta} \times \mathcal{T}}{\mathbb{R}}, as $w_{\eta} = (\partial_z \phi) |_{z=\eta}$. The latter plays a key role in coupling the kinematics and dynamics of the flow via the following nonlinear free-surface conditions due to Zakharov \cite{zakharov1968stability}  
\begin{subequations}
\label{eq:free_surface_equations}
\begin{align}
    \partial_t \eta &= w_{\eta} - \partial_x \eta \partial_x \phi_{\eta} +  w_{\eta} \partial_x \eta \partial_x \eta, \quad \text{on} \quad \Gamma^{\eta} \times \mathcal{T}, \\
    \partial_t \phi_{\eta} &= - g \eta - \tfrac{1}{2} \partial_x \phi_{\eta} \partial_x \phi_{\eta} +  \tfrac{1}{2} w_{\eta}^2 (1 +  \partial_x \eta \partial_x \eta), \quad \text{on} \quad \Gamma^{\eta} \times \mathcal{T}, 
\end{align}
\end{subequations}
with $g = 9.81~[\si{m/s^2}]$ being the gravitational acceleration and $\partial_t$ denoting the time derivative. The above conditions, coupled with the Laplace problem, characterize the nonlinear dispersive behavior of the waves.

\subsubsection{Force computations through an acceleration potential}\label{sec:forces}

Given a known velocity potential, $\phi$, one can compute the total pressure, \define{p}{x,z,t}{\Omega \times \mathcal{T}}{\mathbb{R}}, containing both static and dynamic contributions in the fluid from Bernoulli's equation as
\begin{equation}\label{eq:pressure}
    p = -\rho g z - \rho \partial_t \phi - \rho \tfrac{1}{2} \boldsymbol{\nabla} \phi \cdot  \boldsymbol{\nabla} \phi, \quad \text{in} \quad \Omega \times \mathcal{T},
\end{equation}
where $\rho = 1025 ~ [\si{kg/m^3}]$ is the density of salt water. From the pressure, the instantaneous force, $\boldsymbol{F} = (F_x,F_z) = (F_x(t),F_z(t)): \mathcal{T} \mapsto \mathbb{R}^2$, over the wetted structure boundary, $\Gamma^{\text{s}}$, or part hereof, can be obtained as
\begin{equation}\label{eq:force}
    \boldsymbol{F} =  \int_{\Gamma^{\text{s}}} p ~\boldsymbol{n} ~d \Gamma, \quad \text{for} \quad t \in \mathcal{T}.
\end{equation}

To evaluate these forces, we adopt the acceleration potential approach proposed in \cite{tanizawa1995nonlinear} for coupled fluid and body motions. In this approach, smooth forces are obtained by evaluating the potential variation in time, $\phi_t$, from a second Laplace problem. Both an Eulerian and a Lagrangian version are possible, where the latter is preferred when a moving body boundary is present \cite{tong2021adaptive, xu2023high, hicks2021nonlinear}, as it moves the second-derivative terms of the body boundary condition onto the free surface and into the pressure. In this work, we restrict ourselves to translational body motions. In a Lagrangian frame, we define $\psi = \phi_t + \mathbf{v} \cdot \boldsymbol{\nabla} \phi$, where $\mathbf{v} = (\mathrm{v}_x,\mathrm{v}_z) = (\mathrm{v}_x(t),\mathrm{v}_z(t)): \mathcal{T} \mapsto \mathbb{R}^2$ is the instantaneous velocity of the body derived from its position, $\mathbf{p} = (\mathrm{p}_x,\mathrm{p}_z) = (\mathrm{p}_x(t),\mathrm{p}_z(t)): \mathcal{T} \mapsto \mathbb{R}^2$, of some reference point (e.g., its center), as $\mathbf{v} = \partial_t \mathbf{p}$. Note that we consider rigid bodies, so $\mathbf{v}$ is only a function of time. Moreover, we define the instantaneous acceleration, $\mathbf{a} = (\mathrm{a}_x,\mathrm{a}_z) = (\mathrm{a}_x(t),\mathrm{a}_z(t)): \mathcal{T} \mapsto \mathbb{R}^2$, as $\mathbf{a} = \partial_t \mathbf{v} = \partial_{tt} \mathbf{p}$. This notation is used for all moving structures that follow, including the wave piston. Since $\phi$ is harmonic and $\mathbf{v}$ is uniform in space, so is $\phi_t$ and thereby $\psi$, which satisfies the Laplace problem as
\begin{subequations}\label{eq:Laplace_strong_acc_pot}
\begin{align}
    \boldsymbol{\nabla}^2 \psi  &= 0, \quad \text{in} \quad \Omega, \\
    \psi &= - g\eta - \tfrac{1}{2}\boldsymbol{\nabla} \phi \cdot  \boldsymbol{\nabla} \phi + \mathbf{v} \cdot \boldsymbol{\nabla} \phi, \quad \text{on} \quad \Gamma^{\eta}, \\
    \boldsymbol{\nabla} \psi \cdot \boldsymbol{n} &= \mathbf{a} \cdot \boldsymbol{n}, \quad \text{on} \quad \Gamma^{\text{s}}, \\
    \boldsymbol{\nabla} \psi \cdot \boldsymbol{n} &= \boldsymbol{n} \cdot (\boldsymbol{\nabla} \boldsymbol{\nabla} \phi) \cdot \mathbf{v}\,, \quad \text{on} \quad \Gamma^{i}, \quad \text{for} \quad i\in \{\text{b},\text{w}\}.
\end{align}
\end{subequations}
Moving walls, e.g., a wave piston, are treated as structure boundaries, $\Gamma^{\text{s}}$. Note how a constant position, implying $\mathbf{v} = \mathbf{a} = \boldsymbol{0}$, gives the Eulerian formulation as expected. Also, where the flow is negligible (e.g., in deep water or in the far field), the condition on $\Gamma^{\text{b}}$ and $\Gamma^{\text{w}}$ reduces to $\boldsymbol{\nabla} \psi \cdot \boldsymbol{n} \approx 0$. We note that \eqref{eq:Laplace_strong_acc_pot} has the same operator and boundary partition as the problem for $\phi$ in \eqref{eq:Laplace_strong}, so the discrete system matrix (and its factorization) can be reused. Once the Lagrangian acceleration potential is found, the pressure is simply computed from \eqref{eq:pressure}, where $\partial_t \phi = \psi - \mathbf{v} \cdot \boldsymbol{\nabla} \phi$.
\section{Numerical discretization}\label{sec:numerical_dis}

In this section, we outline the main numerical discretization methods and techniques used for this work. In particular, we focus on the methodological extensions compared with \cite{visbech2026high}. These include arbitrary (optimal) element selection for the unfitted computational domain, the use of non-conformal elements via a Nitsche-mortaring method, and evaluation and integration on the true boundary.

\subsection{The shifted boundary method and the unfitted domain}

\begin{figure}[h]
    \centering
    \begin{subfigure}[b]{0.48\textwidth}
        \centering
        \includegraphics[scale = 0.9]{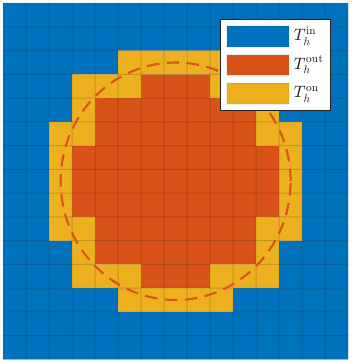}
        \caption{Identification of $\mathcal{T}_h$ into $\mathcal{T}_h^{\text{in}}$, $\mathcal{T}_h^{\text{out}}$, and $\mathcal{T}_h^{\text{on}}$.}
        \label{fig:unfitted_domain_1}
    \end{subfigure}
    \begin{subfigure}[b]{0.48\textwidth}
        \centering
        \includegraphics[scale = 0.9]{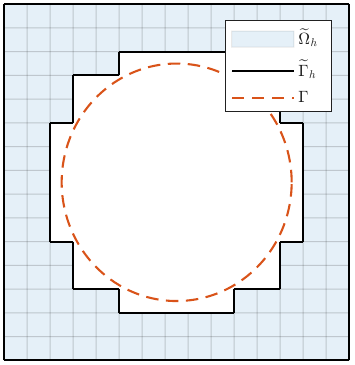}
        \caption{$\tilde{\Omega}_h$ using $\lambda = 0$, i.e., only $\mathcal{T}_h^{\text{in}}$.}
        \label{fig:unfitted_domain_2}
    \end{subfigure}
    \vspace{0.5em}
    \begin{subfigure}[b]{0.48\textwidth}
        \centering
        \includegraphics[scale = 0.9]{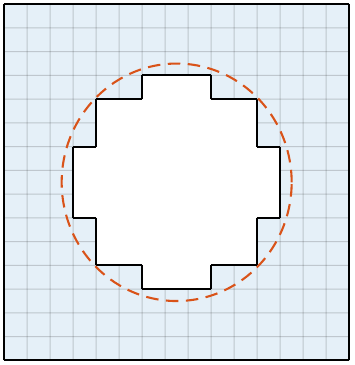}
        \caption{$\tilde{\Omega}_h$ using $\lambda = 1$, i.e., both $\mathcal{T}_h^{\text{in}}$ and $\mathcal{T}_h^{\text{on}}$.}
        \label{fig:unfitted_domain_3}
    \end{subfigure}
    \begin{subfigure}[b]{0.48\textwidth}
        \centering
        \includegraphics[scale = 0.9]{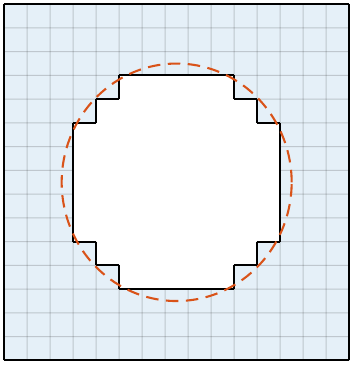}
        \caption{$\tilde{\Omega}_h$ using $\lambda = 0.5$, i.e., $\mathcal{T}_h^{\text{in}}$ and some of $\mathcal{T}_h^{\text{on}}$.}
        \label{fig:unfitted_domain_4}
    \end{subfigure}
    \caption{Conceptualization of how to construct the unfitted domain with different volume fraction criteria, $\lambda$.}
    \label{fig:unfitted_domain}
\end{figure}

The small-cut-cell problem, arising in embedded cut approaches (see, e.g., \cite{burman2015cutfem}), has prompted numerous attempts at stabilization techniques (e.g., recently, see \cite{birke2023dod, berger2024new} and the references therein). To completely circumvent this problem, the shifted boundary method (SBM) was proposed by Main and Scovazzi \cite{main2018shifted_part1, main2018shifted_part2}. It is a finite-element-based approach for solving boundary value problems for elliptic, hyperbolic, and other PDEs on an unfitted, or \textit{surrogate}, computational domain, $\tilde{\Omega}_h$, rather than on a boundary-conformal (fitted) mesh, $\Omega_h$, of the actual \textit{true} domain, $\Omega$. Here, $\tilde{\Omega}_h$ is constructed using whole elements entirely inside $\Omega$ plus, possibly, additional elements that intersect the true boundary, $\Gamma$. Following \cite{visbech2026high}, we recall and slightly modify the construction of the surrogate domain and its boundary as
\begin{itemize}
    \item[i)] construct a regular, background tessellation of non-overlapping, but possibly non-conformal, finite elements denoted by $\mathcal{T}_h$. For this work, we solely consider quadrilateral elements.
    \item[ii)] embed $\Omega$ onto $\mathcal{T}_h$, and identify, e.g., using level sets, elements outside $\Omega$ as $\mathcal{T}_h^{\text{out}}$, inside $\Omega$ as $\mathcal{T}_h^{\text{in}}$, or elements intersecting with $\Gamma$ as $\mathcal{T}_h^{\text{on}}$. With this, we have $\mathcal{T}_h = \mathcal{T}_h^{\text{out}} \cup \mathcal{T}_h^{\text{in}} \cup \mathcal{T}_h^{\text{on}}$. See Figure \ref{fig:unfitted_domain_1} for a visualization.
     \item[iii)] select the unfitted computational surrogate domain, $\tilde{\Omega}_h$, to consist of interior elements, $\mathcal{T}_h^{\text{in}}$, plus additional elements from $\mathcal{T}_h^{\text{on}}$, based on a volume fraction criterion governed by $0 \leq \lambda \leq 1$. In its limits, $\lambda = 0$ implies using none of $\mathcal{T}_h^{\text{on}}$ and $\lambda = 1$ implies using all of $\mathcal{T}_h^{\text{on}}$. See Figure \ref{fig:unfitted_domain_2}--\ref{fig:unfitted_domain_4} for examples using $\lambda = \{0,1,0.5\}$, respectively, and see Section \ref{sec:volume_fraction} for more on this procedure.
\end{itemize}

The SBM rests on modifying the governing equations, often within weak Nitsche-type penalty formulations \cite{nitsche1971variationsprinzip}, and then \textit{shifting} the boundary information/data between $\Gamma$ and $\tilde{\Gamma}_h$ appropriately. This is done using Taylor series expansions and a unique mapping between the boundaries. For high-order SBM formulations \cite{atallah2022high}, more terms in the Taylor series expansion are needed to match the intended approximation order of the scheme. This approach has been shown to preserve, when applied consistently, the optimal rates of convergence. However, in 3D and for very high orders of basis functions, this becomes a cumbersome mathematical exercise. Motivated by this, the polynomial correction was proposed, first to correct for high-order curvature on body-fitted affine meshes and Dirichlet boundary conditions in \cite{ciallella2022shifted}. Later, in \cite{visbech2025spectral}, the methodology was applied to unstructured, unfitted meshes with very high-order basis functions, subject to Neumann and Robin boundary conditions, in the context of the Poisson problem. There, it was shown that changing the element selection and boundary mapping (especially for very high-order basis functions) is beneficial, thereby indirectly bounding the polynomial corrections. Partly motivated by this, the polynomial correction was, very recently, generalized in \cite{ciallella2026generalized} based on a minimization procedure that effectively bounds the growth of the extrapolated polynomial correction in the setting of the classical surrogate boundary definition, i.e., $\lambda = 0$. In this work, we employ the classical polynomial correction of \cite{visbech2025spectral, visbech2026high}, as outlined in Section \ref{sec:weak_form}.

As previously mentioned, a key ingredient in the SBM is the mapping that uniquely connects points on the surrogate boundary, $\tilde{\boldsymbol{x}}=(\tilde{x},\tilde{z}) \in \tilde{\Gamma}_h$, with points on the true boundary, $\boldsymbol{x}=(x,z) \in \Gamma$, as $\boldsymbol{x} = \mathcal{M}(\tilde{\boldsymbol{x}})$, where
\begin{equation}\label{eq:mapping}
     \mathcal{M}(\tilde{\boldsymbol{x}}): \tilde{\Gamma}_h \mapsto \Gamma, \quad \quad \quad \tilde{\boldsymbol{x}} \mapsto \boldsymbol{x}.
\end{equation}
For this work, we choose to map purely vertically between the free-surface boundaries and along the true normal, $\boldsymbol{n}$, for any other boundary. However, we place emphasis on the freedom associated with these operations, as illustrated, e.g., in \cite{visbech2025spectral}. To complete the notation, we define the outward-pointing surrogate normal on $\tilde{\Gamma}_h$ as $\tilde{\boldsymbol{n}} = (\tilde{n}_x,\tilde{n}_z) = (\tilde{n}_x(\tilde{x},\tilde{z}),\tilde{n}_z(\tilde{x},\tilde{z})): \tilde{\Gamma}_h \mapsto \mathbb{R}^2$.

\subsubsection{Element selection based on a volume fraction criterion}\label{sec:volume_fraction}

As mentioned, the original SBM formulation uses only elements that are located entirely inside $\Omega$, i.e., $\mathcal{T}_h^{\text{in}}$ \cite{main2018shifted_part1, main2018shifted_part2}. However, the unfitted methodology also allows for the use of additional elements, i.e., some or all of $\mathcal{T}_h^{\text{on}}$. This idea was investigated in \cite{visbech2025spectral} using all of $\mathcal{T}_h^{\text{on}}$ and with different mappings in \eqref{eq:mapping} and generalized in \cite{yang2024optimal} using parts of $\mathcal{T}_h^{\text{on}}$ based on a volume fraction (in 2D, area fraction) criterion governed by the parameter $0 \leq \lambda \leq 1$. For each element $K \in \mathcal{T}_h^{\text{on}}$, we define the volume fraction as
\begin{equation}\label{eq:volume_fraction}
    \theta_K = \frac{|K \setminus \Omega|}{|K|} = \frac{A_K^{\text{out}}}{A_K}, \quad \text{where} \quad  \theta_K \in  [0,1].
\end{equation}
The evaluation of $\theta_K$ is local to each element and depends solely on $A_K$ (the area of the intersected element) and $A_K^{\text{out}}$ (the area of the intersected element outside $\Omega$). The former is trivial, and for the latter, we approximate $\Gamma$ within $K$ by a straight line between its two intersection points with the element edges, thereby dividing the element into polygons. The shoelace formula is then used to compute the area of the polygon inside $\Omega$, $A_{\text{poly}}$, such that $A_K^{\text{out}} = A_K - A_{\text{poly}}$. An element is included in the surrogate domain if $\theta_K < \lambda$ (the volume fraction criterion), such that
\begin{equation}\label{eq:surrogate_selection}
    \tilde{\Omega}_h =
    \mathcal{T}_h^{\text{in}} \cup
    \left\{ K \in \mathcal{T}_h^{\text{on}} : \theta_K < \lambda \right\} = \bigcup_{n = 1}^{N_{\text{elm}}} \mathcal{T}_h^n,
\end{equation}
where $\mathcal{T}_h^n$ is the $n$th element in $\tilde{\Omega}_h$, which may have non-conformal interfaces between elements (see Section \ref{sec:non_conformal}).

In \cite{yang2024optimal}, it was shown that $\lambda=0.5$, which, intuitively enough, minimizes the difference between the surrogate and the true volume, yields favorable results; hereafter, this is referred to as the \textit{optimal} surrogate boundary selection. This choice has been widely used in subsequent SBM publications; see, e.g., \cite{antonelli2024shifted, colomes2026generalized, yang2025simulating, wichrowski2026geometric}. Note that the generalized SBM (GSBM) in \cite{colomes2026generalized} combines the SBM \cite{main2018shifted_part1}, the weighted SBM (WSBM) \cite{colomes2021weighted}, and the optimal surrogate boundary \cite{yang2024optimal} in one method. The original work in \cite{yang2024optimal} employs the standard piecewise linear finite element basis, while higher-order variants using the volume fraction methodology are found in, e.g., \cite{antonelli2024shifted, wichrowski2026geometric}. For the higher-order case, \cite{wichrowski2026geometric}, in the context of geometric multigrid preconditioners, underscores that the $\lambda$-approach can pose challenges for iterative solvers. In particular, higher polynomial orders, high dimensionality (3D), and the use of $\lambda \neq 0$ increase iteration counts and sensitivity. Also, one might ask whether the optimality of $\lambda=0.5$ is limited to $p=1$, as the extrapolated high-order basis functions grow rapidly outside the element in question, which may give rise to an asymmetric optimum. This question is considered in Section \ref{sec:optimal_element_selection} through a numerical study.

\subsection{Polynomial-corrected variational form}\label{sec:weak_form}

Following \cite{visbech2025spectral, visbech2026high}, we recast the Laplace problem in \eqref{eq:Laplace_strong} using an Aubin-type penalty form \cite{aubin1970approximation} and apply the shifted boundary polynomial corrections on all boundaries. As outlined in Section \ref{sec:volume_fraction}, the volume fraction criterion, $\lambda$, is applied to the structure and non-flat bathymetry boundaries, whereas $\lambda = 0$ is retained for the free surface. This is because numerical experiments show instabilities when integrating the nonlinear free-surface equations in \eqref{eq:free_surface_equations} if elements above $\Gamma^{\eta}$, i.e., $\lambda > 0$, are used to solve the Laplace problem. 
The formal characterization of the stability of embedded methods, particularly the SBM, for wave propagation problems remains an open question. The design of accurate SBM methods free of these artifacts would be facilitated by such formal tools. We refer to \cite{ciallella2026minimization, ciallella2027stability} for a linear study of a similar phenomenon in hyperbolic equations.
 
The discrete variational problem can be written as follows. We seek to find $\phi_h \in \mathcal{V}_h^p$ such that 
\begin{equation}
    a\langle \phi_h,v_h \rangle = b\langle v_h \rangle, \quad \forall v_h \in \mathcal{V}_h^p,
\end{equation}
where $a\langle \phi_h,v_h \rangle$ and $b\langle v_h \rangle$ are the bilinear and linear forms, respectively, and $v_h$ is a test function from the following finite element space of piecewise polynomials of degree $p$ in each direction
\begin{equation}\label{eq:VP}
    \mathcal{V}^p_h = \big\{v_h \in L^2(\tilde{\Omega}_h) : v_h |_{\mathcal{T}_h^n} \in \mathbb{Q}^p(\mathcal{T}_h^n)\ \forall n \in \{1,\ldots, N_{\text{elm}} \},\ v_h \in C^0(\tilde{\Omega}_h \setminus \Upsilon)\big\}.
\end{equation}
Note that $v_h$ is continuous across conforming element interfaces, whereas continuity across the non-conformal interfaces, $\Upsilon$, is only imposed weakly, as we will shortly see in Section \ref{sec:non_conformal}. For conformal meshes, $\Upsilon = \emptyset$, and $\mathcal{V}^p_h$ reduces to the classical space of continuous piecewise polynomials.
The final bilinear and linear forms read
\begin{subequations}\label{eq:Laplace_final_weak_form}
\begin{align}
   a\langle \phi_h,v_h \rangle = ~&(\boldsymbol{\nabla} \phi_h, \boldsymbol{\nabla} v_h)_{\tilde{\Omega}_h} + \tau (\phi_h(\boldsymbol{x}),v_h)_{\tilde{\Gamma}^{\eta}_h} - (\boldsymbol{\nabla} \phi_h \cdot \tilde{\boldsymbol{n}},v_h)_{\tilde{\Gamma}^{\eta}_h} \notag \\
   & + \tilde{n}_{n} (\boldsymbol{\nabla} (\phi_h(\boldsymbol{x}) - \phi_h ) \cdot \boldsymbol{n},v_h)_{\tilde{\Gamma}^{i}_h} - \tilde{n}_{t} (\boldsymbol{\nabla} \phi_h \cdot \boldsymbol{t},v_h)_{\tilde{\Gamma}^{i}_h}, \label{eq:Laplace_final_weak_form_bilinear}  \\
   b\langle v_h \rangle =  ~&\tau (\phi_{\eta},v_h)_{\tilde{\Gamma}^{\eta}_h} + \tilde{n}_{n}(q_i,v_h)_{\tilde{\Gamma}_h^{i}},
\end{align}
\end{subequations}
where $(a,b)_S = \int_S a \cdot b ~ dS$ is the classical inner product over some set $S$, $\tilde{n}_{n}=\tilde{\boldsymbol{n}} \cdot \boldsymbol{n}$, and $\tilde{n}_{t} = \tilde{\boldsymbol{n}} \cdot \boldsymbol{t}$. Moreover, implicit summation over $i \in \{\text{b},\text{w}, \text{s}\}$ is implied and recall the definition $\boldsymbol{x} = \mathcal{M}(\tilde{\boldsymbol{x}})$. Lastly, $\tau$ is the penalty parameter governing the stabilization term in the formulation, which, following \cite{visbech2025spectral}, is set to $\tau = 2/h_{\text{avg}}$, where $h_{\text{avg}}$ is the average element size. The acceleration potential problem in \eqref{eq:Laplace_strong_acc_pot} is discretized identically, with $\phi_{\eta}$ and $q_i$ replaced by their corresponding Dirichlet and Neumann data. Hence, only the linear form changes, and the system matrix is reused.

\subsection{Non-conformal elements via Nitsche-mortaring}\label{sec:non_conformal}

Local mesh refinement is a pivotal feature for problems where either the solution dynamics are highly localized or the geometric length and/or curvature scales of the domain vary, say, across multiple orders of magnitude. Constructing unstructured meshes, e.g., of simplices, graded towards regions that require higher resolution is fairly straightforward, since each interface is shared by exactly two elements with one-to-one conformity, shared nodes, etc. However, when working with structured meshes, as is the natural choice in unfitted methodologies (where mesh generation and domain geometry should be completely decoupled), something more elaborate is needed. One way to grade structured meshes towards some region is through non-conformal element interfaces, where multiple smaller elements share the interface of a larger element. We build our implementation with inspiration from \cite{kopriva2002computation, sert2006spectral, heinz2023high}, yet we acknowledge that the literature on non-conformal interface problems is vast. Non-conformity can target either the $h$ or the $p$ version (or both), i.e., element and/or order misalignment, respectively. In this work, we solely target $h$-type non-conformity and consider the Nitsche-mortaring method \cite{nitsche1971variationsprinzip, stenberg1998mortaring, hansbo2005nitsche} to consistently couple non-matching elements. That is, continuity across the non-conformal interfaces is enforced weakly with respect to the governing equations, i.e., the Laplace problem in our case. First, we introduce some terminology.

\begin{figure}[h]
    \centering
    \includegraphics[scale = 0.80]{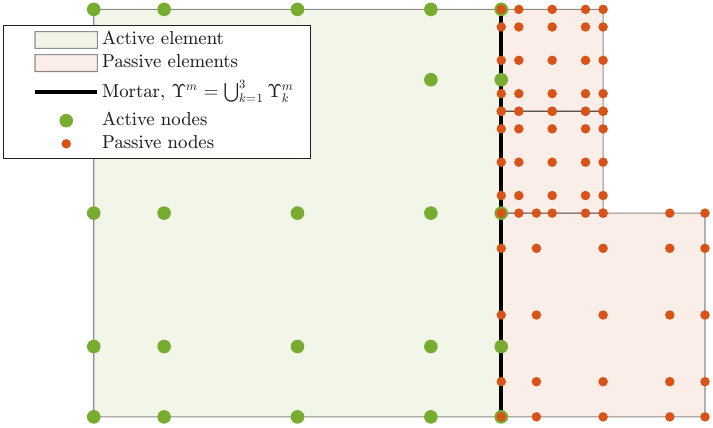}
    \caption{Conceptualization of one mortar (belonging to an active element) and its mortar segments (belonging to three passive elements). Example given with order $p = 4$.}
    \label{fig:concept_non_conforming}
\end{figure}

Let $\Upsilon$ denote the union of all non-conforming element interfaces in the mesh. Next, we adopt the terms \textit{active} (or primary) and \textit{passive} (or secondary) elements, where the active element is the larger element and the passive elements are the smaller elements sharing its interface. Quantities belonging to the active and passive sides are denoted by the superscripts (or subscripts) $+$ and $-$, respectively. Now, $\Upsilon$ is divided into $N_m$ mortars, such that 
\begin{equation}
    \Upsilon = \bigcup_{m=1}^{N_m} \Upsilon^m, \quad \text{where} \quad \Upsilon^{m}=\bigcup_{k=1}^{N_{ms}}\Upsilon^{m}_{k},
\end{equation}
where a mortar, $\Upsilon^m$, is defined as the entire face of an active element. Each mortar can be divided into $N_{ms}$ mortar segments, where $N_{ms} \geq 2$ (as $N_{ms}=1$ implies a conformal interface), based on how many passive elements share/tile the interface of that particular active element. Note that it is assumed that all mortar segments are non-overlapping. As with a mortar, which is equal to the entire interface of an active element, a mortar segment is equal to the entire interface of a passive element. See the conceptualization depicted in Figure \ref{fig:concept_non_conforming} covering one mortar.

Next, we consider the trace of some field, $w$, from either side of the mortar, i.e., one active element contribution and multiple passive element contributions. The former is denoted $w^+$ and the latter $w^-$, from which we define the jump, $[w]$, and the weighted average of the normal flux, $\{ \partial_{n} w \}$, on the mortar as
\begin{equation}\label{eq:jump_and_flux}
[w] = w^+ - w^-, \quad \text{and} \quad \{ \partial_{n} w \} = \alpha_{+} \boldsymbol{\nabla} w^{+} \cdot \boldsymbol{n}^{+} - \alpha_{-} \boldsymbol{\nabla}w^{-} \cdot \boldsymbol{n}^{-},
\end{equation}
where $\alpha_{+}+\alpha_{-}=1$. Following \cite{becker2003finite}, we set $\alpha_{+} = \alpha_{-} = \alpha = 1/2$ to minimize the penalty requirement and use $\alpha$ in the following. Moreover, $\partial_n$ is the derivative in the normal direction, where $\boldsymbol{n}^+$ is the normal belonging to the active element, and $\boldsymbol{n}^-$ to the passive. Consequently, per definition, $\boldsymbol{n}^- = -\boldsymbol{n}^+$. From the bilinear form in \eqref{eq:Laplace_final_weak_form_bilinear}, we have one term governing the domain contributions, namely $(\boldsymbol{\nabla} \phi_h, \boldsymbol{\nabla} v_h)_{\tilde{\Omega}_h}$, which arises from integration by parts and, for conformal interface meshes, is adequate. However, for non-conformal element interfaces across $\Upsilon$, $C^0$-continuity is lost and must be recovered weakly. Thus, we replace
\begin{equation}\label{eq:non_conformal_replacement}
    (\boldsymbol{\nabla} \phi_h, \boldsymbol{\nabla} v_h)_{\tilde{\Omega}_h} \longrightarrow (\boldsymbol{\nabla} \phi_h, \boldsymbol{\nabla} v_h)_{\tilde{\Omega}_h} + a_{\Upsilon}\langle\phi_h,v_h\rangle, \quad \text{if} \quad \Upsilon \neq \emptyset.
\end{equation}
For the elliptic potential equation considered here, the mortaring/interface term in the variational form, $a_{\Upsilon}\langle\phi_h,v_h\rangle$, follows Nitsche's method \cite{nitsche1971variationsprinzip, stenberg1998mortaring, hansbo2005nitsche}. In particular, it consists of three contributions from consistency, symmetry (the adjoint counterpart), and penalty/stabilization, respectively, as
\begin{equation}
    a_{\Upsilon}\langle\phi_h,v_h\rangle = -(\{\partial_{n}\phi_h\},[ v_h])_{\Upsilon} -([\phi_h],\{\partial_{n}v_h\})_{\Upsilon} + \gamma_{\Upsilon}([\phi_h],[ v_h])_{\Upsilon},
\end{equation}
which can be further expanded using \eqref{eq:jump_and_flux} as
\begin{subequations}
    \begin{align}
        (\{\partial_{n}\phi_h\},[ v_h])_{\Upsilon} &= \alpha( \boldsymbol{\nabla}\phi_h^{+} \cdot \boldsymbol{n}^{+}, v_h^{+})_{\Upsilon} -\alpha( \boldsymbol{\nabla}\phi_h^{-} \cdot \boldsymbol{n}^{-}, v_h^{+})_{\Upsilon} -\alpha( \boldsymbol{\nabla}\phi_h^{+} \cdot \boldsymbol{n}^{+}, v_h^{-})_{\Upsilon} +\alpha( \boldsymbol{\nabla}\phi_h^{-} \cdot \boldsymbol{n}^{-}, v_h^{-})_{\Upsilon} \\
        ([\phi_h],\{\partial_{n}v_h\})_{\Upsilon} &= \alpha( \phi_h^{+}, \boldsymbol{\nabla}v_h^{+} \cdot \boldsymbol{n}^{+})_{\Upsilon} -\alpha( \phi_h^{+}, \boldsymbol{\nabla}v_h^{-} \cdot \boldsymbol{n}^{-})_{\Upsilon} -\alpha( \phi_h^{-}, \boldsymbol{\nabla}v_h^{+} \cdot \boldsymbol{n}^{+})_{\Upsilon} +\alpha( \phi_h^{-}, \boldsymbol{\nabla}v_h^{-} \cdot \boldsymbol{n}^{-})_{\Upsilon} \\
        \gamma_{\Upsilon}([\phi_h],[ v_h])_{\Upsilon} &= \gamma_{\Upsilon}( \phi_h^{+}, v_h^{+})_{\Upsilon} -\gamma_{\Upsilon}( \phi_h^{-}, v_h^{+})_{\Upsilon} - \gamma_{\Upsilon}(\phi_h^{+}, v_h^{-})_{\Upsilon} +\gamma_{\Upsilon}( \phi_h^{-}, v_h^{-})_{\Upsilon},
    \end{align}
\end{subequations}
i.e., resulting in a total of 12 additional terms. As is evident, all integrals are performed as traces from each side of the mortar, i.e., including active-active, passive-passive, active-passive, and passive-active contributions, which requires the interpolation operators to be defined consistently between the mortar and its segments. For the penalty parameter, defined segment-wise for the $k$th mortar segment, $\Upsilon_k^m$, of the $m$th mortar, $\Upsilon^m$, we set $\gamma_{\Upsilon} = \gamma_0 ~ p^2 \alpha \big (1/|\Upsilon^m| + 1/|\Upsilon_k^m|\big )$, with $\gamma_0 > \alpha$ where we have used $\gamma_0 = 1$ throughout \cite{becker2003finite}.

We emphasize an additional feature of working with the Nitsche-mortaring method in connection with the unfitted polynomial-corrected shifted boundary method in \eqref{eq:Laplace_final_weak_form}; namely, that both methods work completely independently of each other. One is associated solely with the interfaces between interior elements, and the other solely with the boundary elements of the computational mesh. Also, both are based on Aubin/Nitsche-type penalty forms \cite{aubin1970approximation, nitsche1971variationsprinzip}, which naturally allow for general high-order basis function approximations.

Non-conforming elements, in the context of Cartesian octree structures, have been employed in the traditional SBM setting \cite{yang2024optimal, yang2025octree, yang2025simulating}, where they were shown to i) reduce errors, ii) provide smoother pressure profiles, and iii) improve mass conservation, e.g., for the Poisson problem, linear elasticity, and the Navier-Stokes equations.

To obtain a uniform resolution in the refined regions, i.e., elements that are close to square, an element is split in half (horizontally or vertically) prior to the local refinement whenever its aspect ratio, $h_x/h_z$ or $h_z/h_x$, exceeds two.

\subsection{Evaluation and integration on the true boundary}\label{sec:artificial}

\begin{figure}[h]
    \centering
    \includegraphics[scale=0.8]{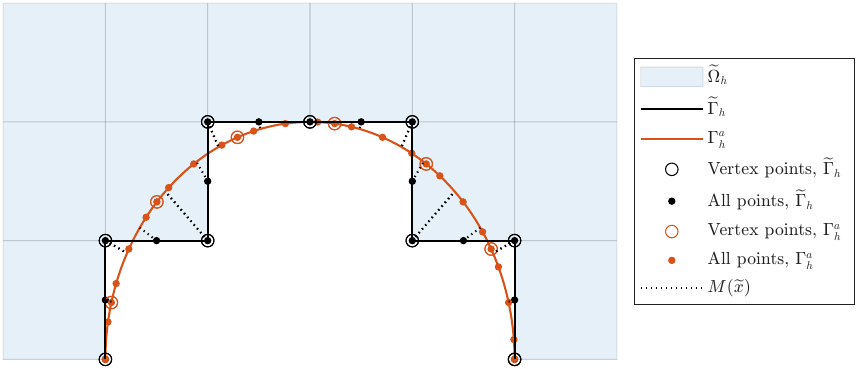}
    \caption{Illustration of an \textit{artificial} boundary (semi-circle) using $p=2$ for $\tilde{\Omega}_h$ and $\tilde{\Gamma}_h$ and $p=4$ for $\Gamma_h^a$.}
    \label{fig:artificial}
\end{figure}

As evident from \eqref{eq:force}, the pressure must be integrated over the wetted surface to compute the force acting on a structure. This operation is not straightforward in unfitted methodologies, as the computational domain, $\tilde{\Omega}_h$, and its boundary, $\tilde{\Gamma}_h$, do not align with the true boundary. To resolve this, we define an \textit{artificial} boundary, $\Gamma_h^a$, which is constructed only once if the shape of the structure is time-invariant and is then simply translated with the structure. The element size and polynomial order of $\Gamma_h^a$ can be chosen freely and are not restricted to those of $\tilde{\Omega}_h$ and $\tilde{\Gamma}_h$. Given the pressure on the unfitted domain, we evaluate it at the true boundary points, $\boldsymbol{x} = \mathcal{M}(\tilde{\boldsymbol{x}})$, using the local polynomial expansion of the corresponding surrogate element, as in the polynomial correction. As these points do not necessarily align with the nodes of $\Gamma_h^a$, the values are interpolated onto $\Gamma_h^a$ using an arbitrary-order polynomial basis, from which the force is integrated exactly using Gauss quadrature. For surface-piercing structures, the wetted surface changes in time; hence, $\Gamma_h^a$ becomes time-dependent and only spans the part of the structure below the instantaneous free surface, $\eta$, similar to the force computations on a vertical wall in \cite{visbech2026high}. A visualization is given in Figure \ref{fig:artificial}, showing the unfitted domain, $\tilde{\Omega}_h$, the unfitted boundary, $\tilde{\Gamma}_h$, and its points (including the vertex points spanning each boundary element), the artificial boundary, $\Gamma_h^a$, and its points (including vertex points), as well as the mapping, $\mathcal{M}(\tilde{\boldsymbol{x}})$. Note that, in the example, $p=2$ is used for $\tilde{\Omega}_h$ and $\tilde{\Gamma}_h$ and $p=4$ for $\Gamma_h^a$.

\subsection{Other numerical aspects}

For brevity, we omit a detailed discussion of other numerical aspects of the proposed model. Since this work is a direct extension of \cite{visbech2026high}, we refer the reader to that paper for additional details. In short, we employ a high-order spectral element method (SEM) \cite{patera1984spectral, karniadakis2005spectral} for the spatial representation of any variable in the unfitted computational fluid domain, $\tilde{\Omega}_h$. That is, we use a tensor-product basis of nodal Lagrange polynomials and modal Legendre polynomials on Gauss-Lobatto-Legendre (GLL) nodes. The main difference compared with \cite{visbech2026high} lies in the non-conformal elements, as discussed in Section \ref{sec:non_conformal}, which require the addition of the Nitsche-mortaring method for the interface problem.
Next, the computational free surface, $\tilde{\Gamma}_h^{\eta}$, and its nonlinear equations in \eqref{eq:free_surface_equations} are discretized spatially, in a strong sense, using arbitrary-order finite difference stencils of at least order $p$ on the GLL nodes \cite{bingham2007accuracy, engsigkarup2009efficient}. Motivated by numerical stability, we add hyperviscosity whenever needed, following \cite{nielsen2020computational, shankar2018hyperviscosity, xu2023high}. The hyperviscosity settings are stated for each numerical experiment in terms of the parameters $m$ and $\gamma$; see \cite{visbech2026high} for their definitions.
The dispersive link, $w_{\eta} = (\partial_z \phi) |_{z=\eta}$, between the Laplace problem in \eqref{eq:Laplace_strong} and the free-surface conditions in \eqref{eq:free_surface_equations} is computed using polynomial-preserving recovery \cite{naga2005polynomial}, as outlined in \cite{visbech2026high}, which yields improved and optimal convergence rates.
The time integration is performed using the classical explicit fourth-order, four-stage Runge-Kutta (ERK4) scheme with a constant time step (specified for each numerical experiment). At each stage, the surrogate domain is updated based on the instantaneous positions of the free surface and structure. If elements are switched on or off, their contributions are added to or removed from the discrete operators accordingly. 
\section{Results}\label{sec:results}

In this section, we conduct various numerical verification and validation tests to demonstrate the model's validity and capabilities. With that, we highlight the new methodological extensions (compared with the work in \cite{visbech2026high}) and showcase the model's capabilities for simulating wave-structure interaction in the context of an unfitted high-order numerical scheme with the possibility of local $h$ (mesh) refinement and arbitrary element selection of the unfitted domain. 

When the spectral element discretization is applied to the Laplace problem in \eqref{eq:Laplace_strong} in weak form, i.e., \eqref{eq:Laplace_final_weak_form} for the unfitted terms and \eqref{eq:non_conformal_replacement} for the non-conformal interface terms, we obtain a large sparse linear system of equations, $\mathcal{A} \boldsymbol{\phi}_h = \boldsymbol{b}$. Here, $\mathcal{A} \in \mathbb{R}^{N^{\Omega}_{\text{dof}} \times N^{\Omega}_{\text{dof}}}$ is the system matrix (containing element, boundary, and interface contributions), $\boldsymbol{b} \in \mathbb{R}^{N^{\Omega}_{\text{dof}}}$ is the system vector (containing boundary data), and $\boldsymbol{\phi}_h \in \mathbb{R}^{N^{\Omega}_{\text{dof}}}$ is the solution vector with $N_{\text{dof}}^{\Omega} = \text{DoF}(\tilde{\Omega}_h)$. For this work, the linear system is solved directly in MATLAB (version R2025b) using a standard sparse Gaussian elimination procedure. For the acceleration potential in \eqref{eq:Laplace_strong_acc_pot}, the same system matrix is reused, and only the right-hand side changes.

\subsection{Verification of non-conformal elements}

\begin{figure}[h]
    \centering
    \begin{subfigure}[b]{0.32\textwidth}
        \centering
        \includegraphics[width=0.85\textwidth]{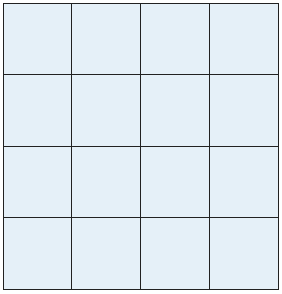}
        \caption{Mesh 1: No refinement. \newline}
        \label{fig:nonconformal_1}
    \end{subfigure}
    \hfill
    \begin{subfigure}[b]{0.32\textwidth}
        \centering
        \includegraphics[width=0.85\textwidth]{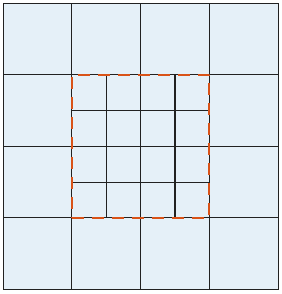}
        \caption{Mesh 2: One level of local refinement in the square (dashed red line).}
        \label{fig:nonconformal_2}
    \end{subfigure}
    \hfill
    \begin{subfigure}[b]{0.32\textwidth}
        \centering
        \includegraphics[width=0.85\textwidth]{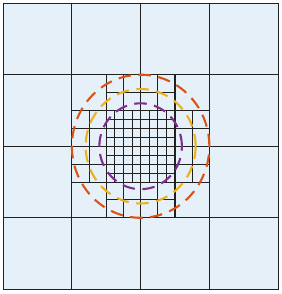}
        \caption{Mesh 3: Three levels of local refinement in the circles (dashed colored lines).}
        \label{fig:nonconformal_3}
    \end{subfigure}
    \caption{Three different mesh configurations. All formed from an initial $N$ by $N$ mesh with $N = 4$.}
    \label{fig:nonconformal}
\end{figure}

For the first numerical test, we seek to verify, using a classical global $h$-refinement procedure, that our non-conformal meshing is properly connected via the Nitsche-mortaring procedure described in Section \ref{sec:non_conformal} and that it converges at the expected rate for any polynomial order. For this, we consider a square domain $0 \leq x \leq 1$ and $-1 \leq z \leq 0$ and use the \textit{method of manufactured solutions}. This transforms our Laplace problem in \eqref{eq:Laplace_strong} into a Poisson problem, with the forcing term and boundary conditions derived from $\phi = \phi(x,z) = \cos(2\pi x + 0.5) \sin(2\pi z + 0.5)$. For this test, the boundary is conformal, and Dirichlet boundary conditions are imposed by directly modifying the system matrix and vector. Three different mesh configurations are considered, as depicted in Figure \ref{fig:nonconformal}, all formed from an initial $N \times N$ mesh with $N = N_x = N_z = 4$. Here, Figure \ref{fig:nonconformal_1} shows the mesh with no refinement, Figure \ref{fig:nonconformal_2} shows one level of refinement in the highlighted square, and Figure \ref{fig:nonconformal_3} shows three recursive levels of refinement based on increasingly smaller circles. Note how, in the latter case, one active element (one mortar) shares its interface with three passive elements (three mortar segments; one of half length and two of quarter length). For the test, we refine as $N \in \{4,8,12,16\}$.

\begin{figure}[h]
    \centering
    \includegraphics[scale=0.9]{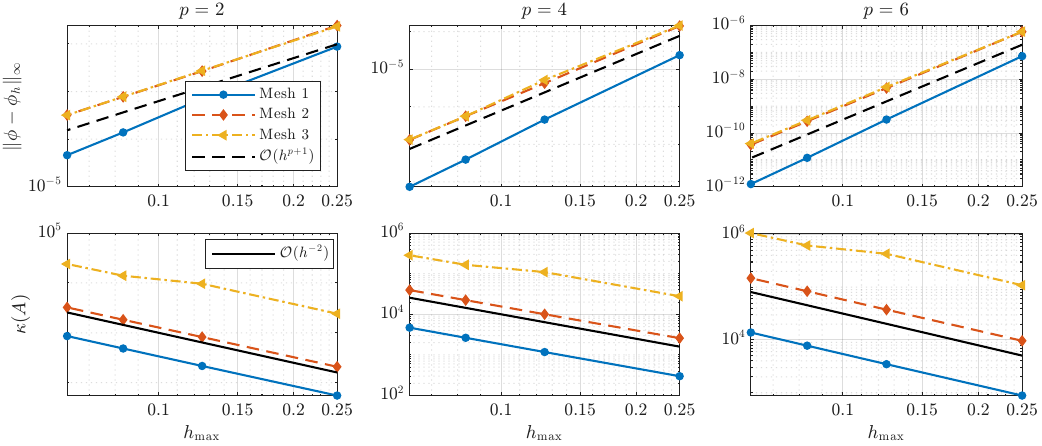}
    \caption{$h$-convergence study for non-conformal elements for $p \in \{2,4,6\}$ (columns). Top row: Error, $\|\phi - \phi_h \|_{\infty}$. Bottom row: Matrix conditioning, $\kappa(\mathcal{A})$.}
    \label{fig:non_conforming_h_convergence}
\end{figure}

The convergence study is shown in Figure \ref{fig:non_conforming_h_convergence} for $p \in \{2,4,6\}$. We observe the expected asymptotic error behavior, $\mathcal{O}(h^{p+1})$, across all mesh configurations. No improvement in error is observed with the non-conformal meshes compared with the conformal ones; however, this is expected, as the chosen manufactured solution requires uniform resolution. The scope of this test is solely to verify the correctness of the implementation and that it retains its convergence rate after introducing the non-conformal elements. Regarding conditioning, the condition number scales asymptotically as $\mathcal{O}(h^{-2})$, with Mesh 3 showing a greater magnitude than Mesh 2, which in turn is greater than Mesh 1, as expected, since smaller elements are used in this setting with increasing local refinement. 

\begin{figure}[h]
    \centering
    \begin{subfigure}[t]{0.32\textwidth}
        \centering
        \includegraphics[width=0.9\textwidth]{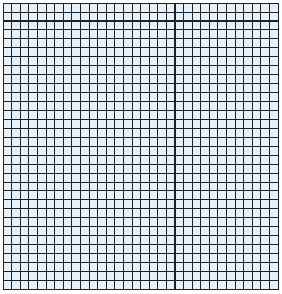}
        \caption{Uniform mesh with $1{,}024$ elements of order $p = 5$ with $25{,}921$ DOFs.}
        \label{fig:gaussian_uniform}
    \end{subfigure}
    \hfill
    \begin{subfigure}[t]{0.32\textwidth}
        \centering
        \includegraphics[width=0.9\textwidth]{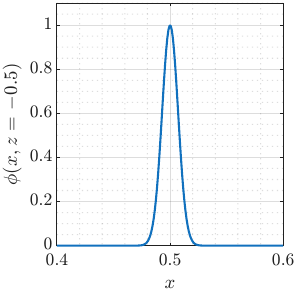}
        \caption{Zoom-in of the localized Gaussian peak.}
        \label{fig:gaussian_solution}
    \end{subfigure}
    \hfill
    \begin{subfigure}[t]{0.32\textwidth}
        \centering
        \includegraphics[width=0.9\textwidth]{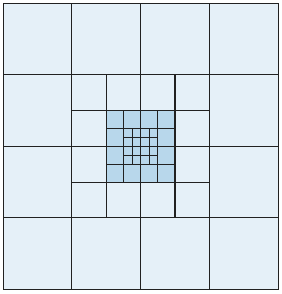}
        \caption{Non-conformal mesh with $52$ elements of order $p = 5$ with $1{,}497$ DOFs.}
        \label{fig:gaussian_nonconformal}
    \end{subfigure}
    \caption{Meshes used to solve for the Gaussian and its solution along $z = -0.5$. Both meshes give an error of $\|\phi - \phi_h \|_{\infty} = 0.0335$ despite the uniform mesh having approximately $17$ times more DOFs.}
    \label{fig:gaussian}
\end{figure}

To demonstrate the cost savings of local refinement, we now target a manufactured solution for a Gaussian with center at $(x_0,z_0) = (0.5,-0.5)$, given by $\phi = \phi(x,z) = e^{-\frac{(x-x_0)^2+(z-z_0)^2}{\sigma^2} }$ with $\sigma=10^{-2}$, i.e., a very localized peak, as shown in Figure \ref{fig:gaussian_solution}. Using the mesh depicted in Figure \ref{fig:gaussian_uniform}, with $1{,}024$ elements of order $p = 5$, yields $25{,}921$ total degrees of freedom (DOFs) and an error of $\|\phi - \phi_h \|_{\infty} = 0.0335$. To achieve the same error, the mesh shown in Figure \ref{fig:gaussian_nonconformal} can be used with only $52$ elements and $1{,}497$ DOFs, i.e., approximately $17$ times fewer DOFs. A similar principle applies to problems involving geometric features at different length/curvature scales, where local non-conformal mesh refinement can be used to capture them, as will be seen in some of the following simulation test cases.

\subsection{A forced cylinder in an infinite domain}\label{sec:cylinder_infinite}

For the next numerical tests, we consider a horizontally forced cylinder of radius $R$ in an infinite domain, i.e., without a free surface, where the exact solution for an unbounded fluid is imposed on the outer boundary of a truncated domain. The cylinder's prescribed position (center) is $\mathbf{p}(t) = (\mathrm{p}_x(t),\mathrm{p}_z(t)) = \big(\frac{L_x}{2} + \frac{U}{\omega}\sin(\omega t), -\frac{L_z}{2}\big)$, with velocity $\mathbf{v} = \partial_t \mathbf{p}$ and acceleration $\mathbf{a} = \partial_{tt} \mathbf{p}$, where $L_x$ and $L_z$ are the domain lengths with $0 \leq x \leq L_x$ and $-L_z \leq z \leq 0$. An exact expression for the velocity potential is $\phi = \phi(x,z,t) = -\frac{R^2U}{\varrho(x,z,t)}\cos(\omega t) \cos(\theta(x,z,t))$, where $\varrho = \sqrt{(x-\mathrm{p}_x)^2 + (z-\mathrm{p}_z)^2}$ and $\theta = \text{atan2}(z-\mathrm{p}_z,x-\mathrm{p}_x)$ are the polar coordinates relative to the cylinder center. From this solution, expressions for the Dirichlet and Neumann boundary conditions can be derived. Here, we consider conformal weakly imposed Dirichlet conditions on the outer boundary and Neumann conditions on the cylinder, treated in the unfitted setting, as shown in Figure \ref{fig:unfitted_domain}. This test is used below to investigate several aspects of the numerical method. For all the cases, we use $U = 0.2~[\si{m/s}]$, $\omega = 1~[\si{rad/s}]$, $L_x = L_z = 3~[\si{m}]$, and $R = 1~[\si{m}]$.

\subsubsection{Optimal element selection}\label{sec:optimal_element_selection}

In the first case, we investigate optimal element selection using the volume fraction criterion, $\lambda$, as outlined in Section \ref{sec:volume_fraction}. For this, we consider no motion, i.e., $t = 0$, and perform a classical $h$-refinement study with $\lambda \in \{0,0.01,\ldots,1\}$. As seen multiple times for unfitted methods, especially high-order ones, a classical mesh-refinement test can be constructed favorably, for example, by halving a well-behaved discretization \cite{antonelli2026isogeometric, ciallella2026generalized, gorgi2026isogeometric, visbech2026high}. However, this approach hides the mesh-dependent error (ranging from favorable to unfavorable meshes), which is undesirable. Therefore, we perform successive refinement, starting with $N = N_x = N_z = 6$, which, for $\lambda=0$, yields exactly one element between the outer and inner boundaries. Thereafter, we refine as $N \in \{6,7,\ldots,64\}$, yielding background meshes ranging from $N_{\text{elm}}=36$ to $N_{\text{elm}}=4{,}096$ elements. As a \textit{fair} measure, we make a linear fit of all the errors, from which the convergence rate/slope/order, $\mathcal{O}(h^{m})$, and error levels can be estimated. 

\begin{figure}[h]
    \centering
    \includegraphics[scale=0.80]{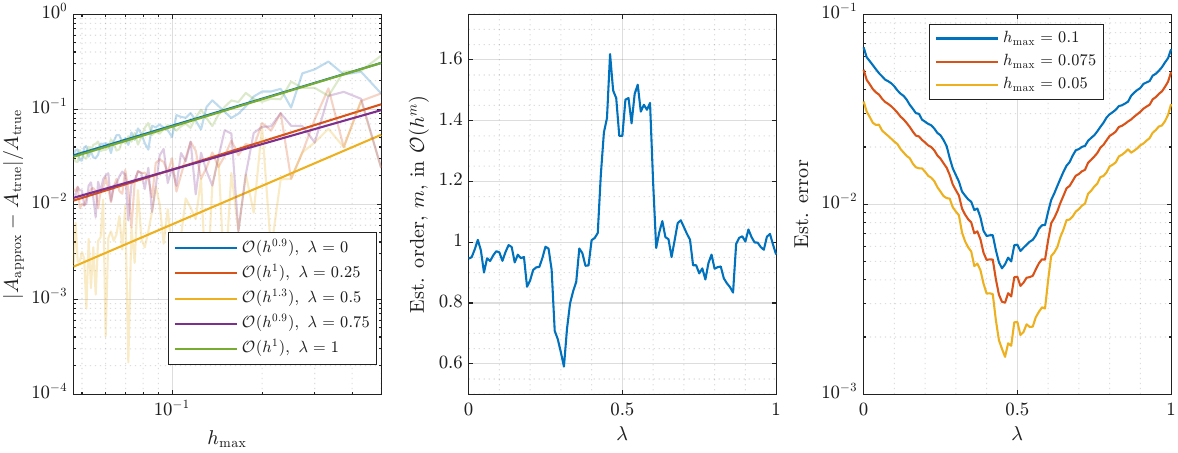}
    \caption{Analysis of surrogate area for different values of $\lambda$. Left: Relative absolute error for selected values of $\lambda \in \{0,0.25,\ldots,1\}$ under successive $h$-refinement. Transparent lines are all errors, and non-transparent is a linear fit.
    Middle: Estimated order for $0 \leq \lambda \leq 1$.
    Right: Estimated error at $h_{\max} = 1/20$ for $0 \leq \lambda \leq 1$.}
    \label{fig:lambda_vary_area}
\end{figure}

As a sanity check, we first consider the results in Figure \ref{fig:lambda_vary_area}, where the main motivation for using the volume fraction criterion, namely: ``\textit{how close is the surrogate volume to the true volume?}'' \cite{yang2024optimal}, is examined and qualitatively compared with \cite{yang2024optimal}. We do so by measuring the relative absolute error in area as $|A_{\text{approx}} - A_{\text{true}} |/A_{\text{true}} $. The error convergence is shown in Figure \ref{fig:lambda_vary_area} (left) for selected values of $\lambda \in \{0,0.25,\ldots,1\}$. We show both the highly mesh-dependent errors (transparent lines) and the aforementioned linear fit (non-transparent lines). For the selected values of $\lambda$, it is evident that $\lambda = 0.5$ provides the most accurate area approximations, both in terms of estimated order and error level. The approximation degrades as $\lambda$ deviates from this optimum; values of $\lambda = 0.5 \pm 0.25$ yield lower errors than $\lambda = 0.5 \pm 0.5$. For all values of $0 \leq \lambda \leq 1$, the estimated order/slope is shown in Figure \ref{fig:lambda_vary_area} (middle), and the estimated error level at $h_{\max}= 1/20$ is shown in Figure \ref{fig:lambda_vary_area} (right). Regarding the error level, we obtain qualitative agreement with Figs. 5 and 6 in \cite{yang2024optimal}. Note that \cite{yang2024optimal} approximates a non-curved structure (rotated square) in these tests. Yet we observe a slight asymmetry in the peak, which is attributed to the linear approximation of the intersected circular arc used to estimate the volume fraction (see Section \ref{sec:volume_fraction}). Ultimately, this creates a bias toward slightly lower values of $\lambda$ relative to the optimal value, in this case, $\lambda = 0.46$. As for the estimated order, we observe improved convergence for $0.4 \leq \lambda \leq 0.6$. In general, the highly mesh-dependent nature of unfitted meshes, especially during successive mesh refinement or when elements are switched on and off for moving meshes, is evident even in this simple test case. The error decrease is non-monotone in all cases, as is common with embedded methods. We can see, however, that the deviations from the linear fit are both larger and of higher frequency when approaching the optimal value of $\lambda$. This indicates a stronger dependence on the mesh size.

\begin{figure}[h]
    \centering
    \includegraphics[scale=0.9]{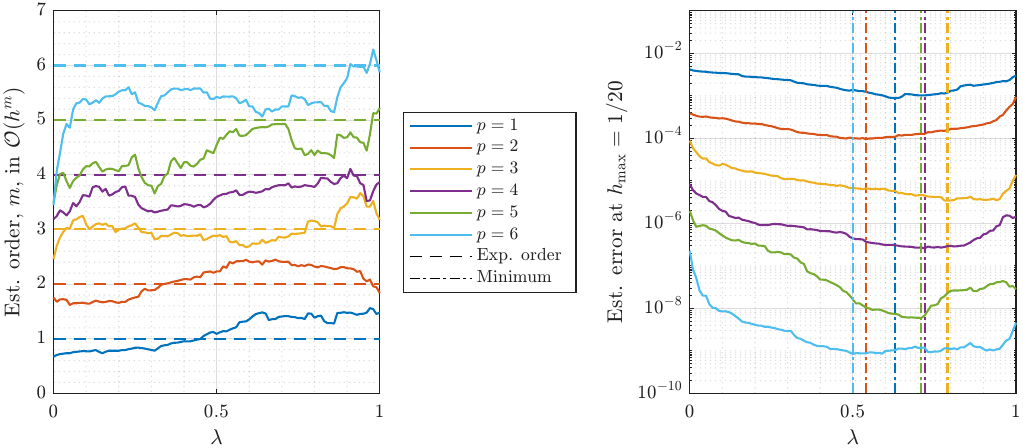}
    \caption{Estimated convergence orders (left) and error levels (right) for the $h$-convergence refinement test for a cylinder in an infinite domain at $t = 0$. Condensed results of Figure \ref{fig:lambda_vary_h_convergence} in Appendix \ref{app:lambda_vary_h_convergence} for all $\lambda$.}
    \label{fig:lambda_vary_estimate}
\end{figure}

Next, we turn to a classical $h$-convergence study of the primary solution to the Laplace problem in \eqref{eq:Laplace_strong}. For this, we consider polynomial orders $p \in \{1,\ldots,6\}$ and use the same successive-refinement meshes as before. For selected values of $\lambda \in \{0,0.25,\ldots,1\}$. The full convergence study is reported in Appendix \ref{app:lambda_vary_h_convergence}, in Figure \ref{fig:lambda_vary_h_convergence}.
For all values of $0 \leq \lambda \leq 1$, the estimated orders of the linear fit and the estimated error levels at $h_{\max}=1/20$ are shown in Figure \ref{fig:lambda_vary_estimate} (left and right, respectively). As for the estimated order, it is roughly as expected, namely $\mathcal{O}(h^p)$ \cite{visbech2025spectral}. For some values of $\lambda$, it is slightly below, and for others slightly above. In general (visually), it appears to be favorable to be in the second half of the $\lambda$ range. Based on the expected error level at $h_{\max}=1/20$, a favorable region appears to be $0.5 \leq \lambda \leq 0.75$.

For all subsequent computations for the embedding of structures and non-flat bathymetry, we use a value of $\lambda=0.5$, which our numerical experiments and the literature \cite{yang2024optimal, yang2025octree, yang2025simulating} indicate to be an optimum. For stability reasons, we use instead $\lambda=0$ for the embedding of the moving free surface. This has again been numerically shown to be the best solution for avoiding spurious artifacts (or even blow-up). We emphasize that this is essentially a numerical observation and, as such, remains problem-dependent to some extent. Improvements in these results could be obtained, e.g., by considering other mappings in \eqref{eq:mapping} \cite{visbech2025spectral}, though that remains an open research question. 

\subsubsection{Force computations on a moving cylinder}\label{sec:force_moving_cylinder_infinite}

For the next case, we compute the time-dependent force on the cylinder as it is translated horizontally within the mesh. As the cylinder moves, elements are repeatedly turned \textit{on} and \textit{off} based on their locations. Different resolutions, mesh configurations, and the mapping \eqref{eq:mapping} lead to time-dependent truncation errors in $\phi_h$, which (despite being small) can jump by multiple orders of magnitude from one time step to the next; see, e.g., \cite{lee2011sources, xu2023high, colomes2021weighted, hicks2020development, kontos2016robust}. From $\phi_h$, we need its time derivative, $\partial_t \phi_h$, which is required for the pressure in \eqref{eq:pressure}, which in turn is needed for the force computation in \eqref{eq:force}. A classical approach to approximating $\partial_t \phi_h$ is a finite difference in time, with order matching that of the overall numerical scheme. However, applying this to a quantity with time-dependent truncation errors (due to changes in the mesh) can pollute the final force signal (introducing spurious oscillations). Motivated by this, we compute an acceleration potential from the auxiliary Laplace problem   \eqref{eq:Laplace_strong_acc_pot}, as discussed in section \ref{sec:forces}. In the following, we qualitatively compare the exact horizontal force, $F_x^{\text{true}}(t) = \rho \pi U \omega R^2 \sin(\omega t)$, derived from the exact velocity potential, with the numerical solutions obtained using a finite difference (FD) approach and the acceleration potential (AP) approach. As a more extensive measure of the smoothness of the force signal, we also consider the first and second time derivatives, $\partial_t F_x(t)$ and $\partial_{tt} F_x(t)$, respectively. These are computed as a post-processing step using a very high-order finite-difference stencil to avoid introducing additional numerical errors. For the simulation, we consider a polynomial degree of $p=5$ and three different meshes with $N \in \{12, 24, 48\}$. The artificial mesh of the cylinder is matched to that of the uniform background mesh (in both element size and polynomial order). For the temporal part, we simulate for one oscillation period using a time resolution of $\Delta t = T/100$, where $T = 2 \pi~[\si{s}]$.

\begin{figure}[h]
    \centering
    \includegraphics[scale=0.85]{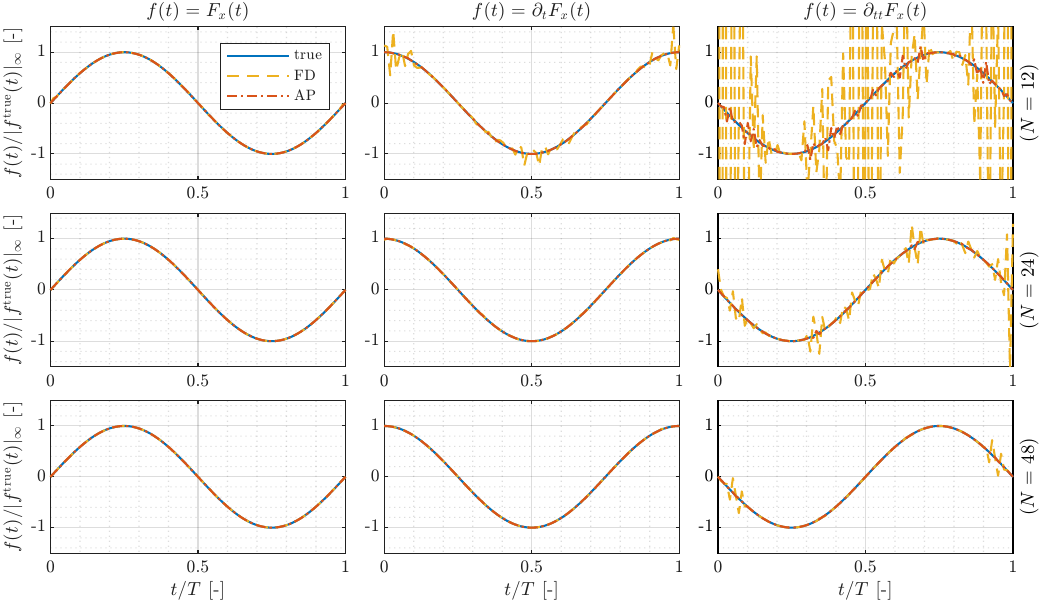}
    \caption{Force calculations of a moving cylinder in an infinite domain using finite differences (FD) and an acceleration potential (AP). Columns: $F_x(t)$, $\partial_t F_x(t)$, and $\partial_{tt} F_x(t)$, respectively. Rows: Increasing resolutions as $N \in \{12, 24, 48\}$.}
    \label{fig:moving_cylinder_infinite_domain_forces}
\end{figure}

The results are shown in Figure \ref{fig:moving_cylinder_infinite_domain_forces}. Each column shows the true and two numerical solutions (FD and AP) for $F_x(t)$, $\partial_t F_x(t)$, and $\partial_{tt} F_x(t)$. Each row corresponds to a different mesh resolution for $N \in \{12, 24, 48\}$. In the first column, no visual differences are apparent in $F_x(t)$. In the second column, showing $\partial_t F_x(t)$, spurious oscillations are clearly present at the lowest resolution ($N = 12$) with the FD approach, but refining the mesh visually eliminates this behavior. In the third column, showing $\partial_{tt} F_x(t)$, large oscillations are present at the lowest resolution for both numerical approaches. Refining the mesh completely removes the oscillations (visually) for the AP approach and heavily reduces them for the FD approach. In general (not shown for brevity), the AP approach yields relative absolute errors that are one to two orders of magnitude lower than those of the FD approach at the same convergence rate. All results are consistent with similar numerical tests in the literature \cite{xu2023high, lee2011sources, hicks2020development, kontos2016robust}.

\subsection{Solitary wave interactions with a submerged cylinder}\label{sec:soliton}

Next, we consider the validation case in which a soliton interacts with a fixed, fully submerged cylinder. Here, the numerical solution can be compared with the experiments of \cite{aristodemo2017solitary}. In total, 16 tests were conducted for $0.079  \leq a/h \leq 0.197~[\text{-}]$, where $a$ is the soliton amplitude and $h = 0.4 ~[\si{m}]$ is the still water depth. These test cases span Keulegan-Carpenter (KC) numbers in the range $4.82 \leq \text{KC} \leq 8.37$; thus, vortex shedding is expected in all cases, i.e., the flow is outside the potential-flow regime when shedding begins. This must be kept in mind when analyzing the results that follow. The domain spans $0 \leq x \leq L_x$ with $L_x = 30~[\si{m}]$ and $-h \leq z \leq \eta$. Since $\eta \geq 0$ (apart from a small dispersive tail), the background mesh is placed in $-h \leq z \leq 0$, such that the surrogate free surface, $\tilde{\Gamma}^{\eta}_h$, remains inside the fluid throughout the simulation. The cylinder is fixed with its center at $\mathbf{p} = (2L_x/3,-h/2)$ and has radius $R/h = 0.15875~[\text{-}]$. The soliton is initialized at $x = L_x/3$ and propagated for approximately $20 ~[\si{m}]$ so that its interaction with the cylinder is complete. We apply no wave absorption at the right boundary, and thereby assume that the reflected soliton does not influence the simulation. We initialize the wave tank using the spectrally accurate method presented in \cite{dutykh2014efficient}, as outlined in \cite{visbech2026high}.

\begin{figure}[h]
    \centering
    \includegraphics[scale=0.9]{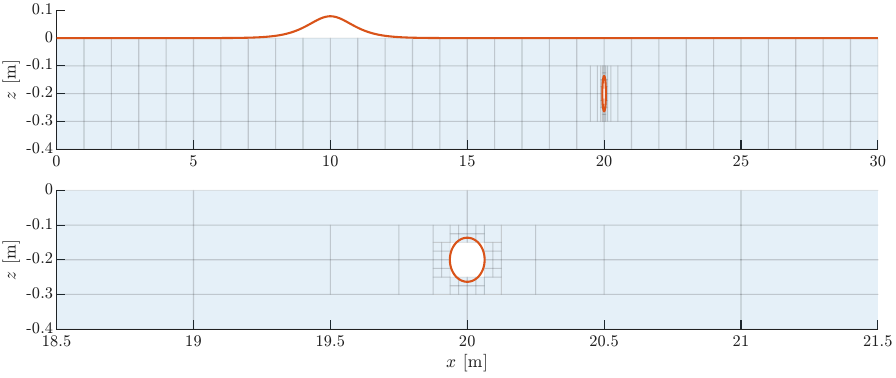}
    \caption{Mesh for a soliton interacting with a fixed, fully submerged cylinder. Top: Entire mesh showing the free surface and the cylinder in red. Bottom: Zoom-in around the cylinder using local non-conformal element refinement.}
    \label{fig:soliton_fixed_cylinder_mesh}
\end{figure}

To set the spatial resolution of the simulation, we use three parameters: the polynomial order, $p$; the initial horizontal resolution, $N_x$; and the final uniform resolution around the cylinder, $N_c$, given as the number of surrogate boundary elements around the cylinder. For all cases, we fix the vertical resolution to $N_z = 4$ elements and the time step to $\Delta t = 0.01 ~[\si{s}]$ with no added hyperviscosity. We tested combinations of $p \in \{1,\ldots,6\}$, $N_x \in \{30, 60, 120, 240\}$, and $N_c \in \{16,36,72,144\}$ to study the convergence of i) the free-surface elevation right above the cylinder, $\eta_c(t)$, ii) the total horizontal force, $F_x(t)$, and iii) the vertical force, $F_z(t)$, for the test case $a/h = 0.197~[\text{-}]$. From this analysis (omitted for brevity), we chose the simplest mesh that yields visually converged results across all input parameters, i.e., $p=4$, $N_x = 30$, $N_c = 16$, underscoring how well high-order basis functions resolve wave dynamics. The total system has $N_{\text{elm}} = 164$ elements and $2{,}896$ DOFs, consistent with \cite{engsigkarup2019mixed}, which uses the same test case. This mesh is shown (both in its entirety and as a zoom-in around the cylinder) in Figure \ref{fig:soliton_fixed_cylinder_mesh}. Note that, as described in Section \ref{sec:non_conformal}, the initial elements have been split to obtain a uniform resolution near the cylinder.

\begin{figure}[h]
    \centering
    \includegraphics[scale=0.9]{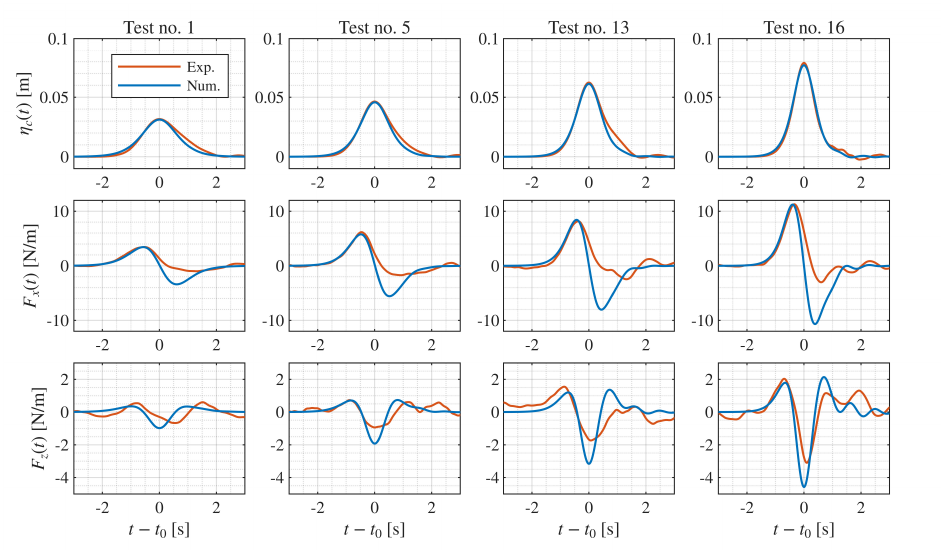}
    \caption{Results of a soliton interacting with a fixed, fully submerged cylinder showing experimental results (Exp.) from \cite{aristodemo2017solitary} and numerical results (Num.) from the present model. Columns: Different test cases of increasing amplitude. Top row: Free-surface elevation at the top of the cylinder, $\eta_c(t)$, where $t_0$ depends on the time at which the maximum elevation occurs. Middle row: Total horizontal force, $F_x(t)$. Bottom row: Total vertical force, $F_z(t)$. }
    \label{fig:soliton_fixed_cylinder}
\end{figure}

With this resolution, we now run all 16 test cases from \cite{aristodemo2017solitary} and compare them with the experimental data. Four simulations (chosen to span the range of $a/h$ linearly) are shown in Figure \ref{fig:soliton_fixed_cylinder}. We emphasize that our potential-flow-based model does not include drag and lift contributions. First, considering $\eta_c(t)$ shifted in time by $t_0$, which denotes the time of maximum free-surface elevation over the cylinder, we observe fairly good agreement with the experiments, especially for $t-t_0 < 0$. For the most extreme case (Test no. 16), oscillations due to vortex shedding are visible in the profile for $t-t_0 > 0$. Looking at $F_x(t)$, the agreement is very satisfactory before $t_0$, after which the potential-flow model tends to overpredict the negative force due to missing drag contributions. Lastly, considering $F_z(t)$, we again observe good agreement with the experiments in both the overall trend and the peaks. After $t_0$, the lift forces are important (as a positive contribution); thus, the model overpredicts the negative vertical force. For more on this and why purely inertia-based formulations might be limited, see \cite{aristodemo2017solitary, aristodemo2020experimental}. In general, our potential-flow-based simulations are accurate up to the crest and thereafter overpredict negative forces because they omit drag and lift contributions as the viscous vortex-shedding wake develops behind the cylinder. Note also that the numerical simulations use the density of salt water, whereas the experiments were carried out in fresh water. This ultimately introduces a small additional error; however, it is minor and would not influence the qualitative outcome of the analysis.

\subsection{Forced fully submerged cylinder under a free surface}\label{sec:moving_submerged_cylinder}

Next, we consider the verification case of a fully submerged cylinder that moves horizontally or vertically beneath a free surface. Here, we compare with the semi-analytical results (multipole expansion) obtained in \cite{wu1993hydrodynamic}, where the cylinder undergoes large-amplitude motions that induce nonlinear forces while remaining subject only to linearized free-surface conditions. To replicate this setup, we also linearize the free-surface conditions for this test, as the aim is to demonstrate that the nonlinear force components arising from large-amplitude body motions are reproduced. Similar numerical comparisons are available, e.g., in \cite{guerber2012fully, amini2019nonlinear}. The cylinder motion is in the range $0.2 \leq A/R \leq 1.75~[\text{-}]$, where $R = 1~[\si{m}]$ is the cylinder radius and $A$ is its oscillation amplitude. The domain spans $0 \leq x \leq 20L$ and $-h \leq z \leq 0$, with depth $h = 30R$ (deep water) and $L$ the wavelength of the free-surface wave induced by the cylinder's motions (based on linear theory), i.e., $L = 2\pi$ when $kR = 1~[\text{-}]$. From the deep water approximation ($kh = 30 \gg \pi$), $\omega = \sqrt{gk}$ and $T = 2\pi/\omega$. The cylinder's center, $\mathbf{p}(t)$, oscillates about its mean position, $(10L,-3R)$, either horizontally, $\mathbf{p}(t) = (10L + r(t) A \sin(\omega t), -3R)$, or vertically, $\mathbf{p}(t) = (10L, -3R + r(t) A \sin(\omega t))$, where $r(t)$ is a ramp function (see below). Moreover, reflections are assumed to be insignificant given the chosen domain size and simulation duration.

For the simulation, we run for a total of $10T$ with a ramp-up period (to minimize impulsive dynamics in the systems) of $T_r = 3T$ and a time step of $\Delta t = T/100$. For the ramp function, we use the quintic smoothstep function
\begin{equation}\label{eq:ramp}
    r(t) = \begin{cases} 10\tau^3 - 15\tau^4 + 6\tau^5, & t < T_r, \\ 1, & t \geq T_r, \end{cases} \qquad \tau = t/T_r,
\end{equation}
which ensures a continuous displacement, velocity, and acceleration at $t = 0$ and $t = T_r$, as required by the body boundary conditions in \eqref{eq:Laplace_strong} and \eqref{eq:Laplace_strong_acc_pot}. This ramp function is used for all moving structures in the following, and the velocity, $\mathbf{v} = \partial_t \mathbf{p}$, and acceleration, $\mathbf{a} = \partial_{tt} \mathbf{p}$, are obtained by analytical time differentiation. The spatial resolution is chosen based on visual grid convergence in the final free-surface profile, $\eta(x,10T)$, and the total force signals, $F(t)$, by varying $p$, $N_x$, and $N_c$ as done in Section \ref{sec:soliton}. For the following results, we choose $p = 5$, $N_x = 80$ (four elements per wavelength), and $N_c \approx 54$. The latter is approximate because the computational/unfitted mesh changes over time. Moreover, the initial mesh has $N_z=2$ elements (uniform in vertical size), and the top row of elements is successively split horizontally in half until its vertical length is smaller than $(2-A/R)R$, after which non-conformal mesh refinement is applied around the cylinder to make a uniform mesh representation in the entire movement area. With this strategy, the mesh also depends on the movement ratio, $A/R$.

\begin{figure}[h]
    \centering
    \includegraphics[scale=0.9]{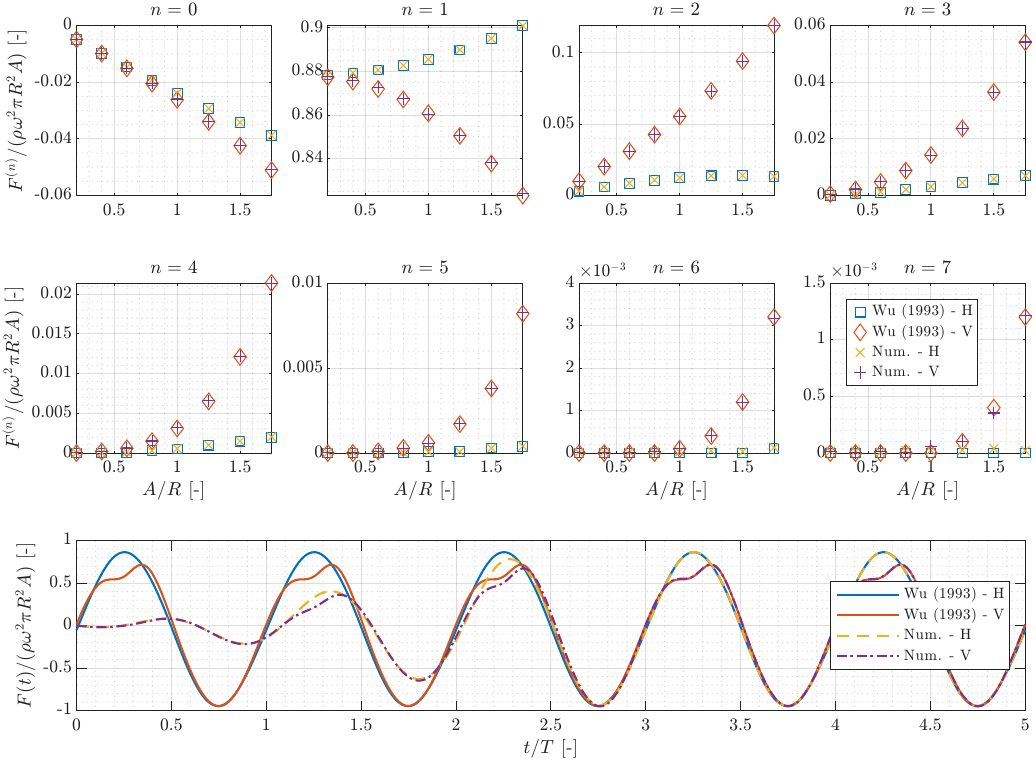}
    \caption{Results for forced horizontal (H) and vertical (V) motions of a fully submerged cylinder subject to a free surface. Semi-analytical results from \cite{wu1993hydrodynamic} (Wu (1993)) and the presented model (Num.). All for the case of $kR = 1~[\text{-}]$. Bottom: Force signals for the most extreme case, $A/R = 1.75~[\text{-}]$, over the first $5T$, note the ramp-up period of $3T$. Top two rows: $n$th-order harmonics from the Fourier expansion in \eqref{eq:Fourier}.}
    \label{fig:moving_submerged_cylinder}
\end{figure}

The results are shown in Figure \ref{fig:moving_submerged_cylinder}. Focusing on the two top rows, which depict the first eight harmonics of the force signal, expressed in the following Fourier expansion (approximated by a least-squares fit over $3T \leq t \leq 10T$, i.e., after the ramp-up) as
\begin{equation}\label{eq:Fourier}
    \frac{F(t)}{\rho A \pi R^2 \omega^2}=F^{(0)}+\sum_{n \geq 1} F^{(n)} \sin \left(n \omega t+\psi^{(n)}\right),
\end{equation}
where $\psi^{(n)}$ is the phase shift. Note that the force signals are total forces, $F(t) = F_x(t)+F_z(t)$. For the vertical movement, $F_x(t) = 0$ due to symmetry. For the horizontal motion, $F_x(t)$ contributes to the odd harmonics, whereas $F_z(t)$ contributes to the even harmonics (including the mean force). Consult \cite{wu1993hydrodynamic} for more details. In general, visual discrepancies are only observed in some cases at the very highest harmonics ($n = 6$ and $n = 7$), which may call for more resolution or be limited by the truncation of the multipole expansion in \cite{wu1993hydrodynamic} to four digits. It is clear that both movements experience a downward shift in the mean force ($n=0$), while the horizontal movement increases its first-order component ($n=1$) and the vertical movement decreases it. For all higher-order harmonics ($n \geq 2$), the vertical motion clearly dominates the horizontal in terms of nonlinearity. Now, considering the bottom plot in Figure \ref{fig:moving_submerged_cylinder}, we have the two computed force signals together with a reconstructed signal using \eqref{eq:Fourier} and the phases of the computed signals. First of all, the ramp-up period is evident for $t < T_r$, and thereafter, close-to-perfect visual agreement is observed. Note how nonlinearity in the force signals (harmonics $n\geq 2$) changes the profile of the force compared to the lower-order harmonics-dominated horizontal movement.

All simulations above use the Lagrangian acceleration potential outlined in Section \ref{sec:forces}. For comparison, they were also run with the Eulerian version and with the finite-difference approach of Section \ref{sec:force_moving_cylinder_infinite}. Although not shown for brevity, the Lagrangian version yields significantly more accurate and smoother force signals than the other two, in line with observations in, e.g., \cite{xu2023high, tong2021adaptive}.

\subsection{Wave generation from a wave piston}

For the next two numerical experiments, we consider wave generation by moving a vertically aligned wave piston in a prescribed oscillatory horizontal motion. In both cases, the piston is positioned to the left of the domain, with its face at the horizontal position $\mathrm{p}_x(t)$ and mean position $x_0 = 0~[\si{m}]$. Absorption zones are located on the right side. Here, we employ relaxation zones \cite{larsen1983open}, using a high-order step function for the relaxation function as detailed in \cite{visbech2026high}.

\subsubsection{Regular waves on a flat bathymetry}\label{sec:regular_wave_flat_bed}

In the first experiment, we consider a wave tank with flat bathymetry and compare the results with the experimental data of \cite{chapalain1992observed}. The domain spans $0 \leq x \leq 40~[\si{m}]$ in the horizontal direction, with the first $25~[\si{m}]$ as the target domain and the remaining $15~[\si{m}]$ for wave absorption. In the vertical direction, we have $-h\leq z \leq \eta$, where $h = 0.4~[\si{m}]$. The piston moves horizontally as $\mathrm{p}_x(t) = x_0 + r(t) A_s \sin(\omega t)$, where $A_s$ is the piston stroke amplitude, and $\omega = 2\pi/T$ is the piston frequency. We consider two tests, Test A and Test B, given as
\begin{center}
    \textbf{Test A}: $A_s = 0.078~[\si{m}]$, $T = 2.5~[\si{s}]$, $L = 4.74~[\si{m}]$, \hspace{10mm}\textbf{Test B}: $A_s = 0.113~[\si{m}]$, $T = 3.5~[\si{s}]$, $L = 6.78~[\si{m}]$,
\end{center}
where $L$ is the expected wavelength (based on linear theory). Note that the absorption zone length exceeds $2L$ in both tests. Both cases have a first-harmonic wave amplitude of $A = 0.042~[\si{m}]$. For the simulation, we run for a total of $15T$, with a ramp-up over the first $3T$ using $r(t)$ in \eqref{eq:ramp}. A fixed time step of $\Delta t = T/100$ is employed. Moreover, numerical stabilization via added hyperviscosity was necessary, with parameters $(m,\gamma) = (3,1)$. The background mesh spans $A_s \leq x \leq 40~[\si{m}]$ horizontally and $-h\leq z \leq -A$ vertically. With this setup, the piston oscillates just to the left of the leftmost surrogate boundary, which remains fixed in time. Hence, the piston motion enters solely through the shifted boundary conditions, mapped horizontally onto $\mathrm{p}_x(t)$, without any re-meshing.

\begin{figure}[h]
    \centering
    \includegraphics[scale = 0.9]{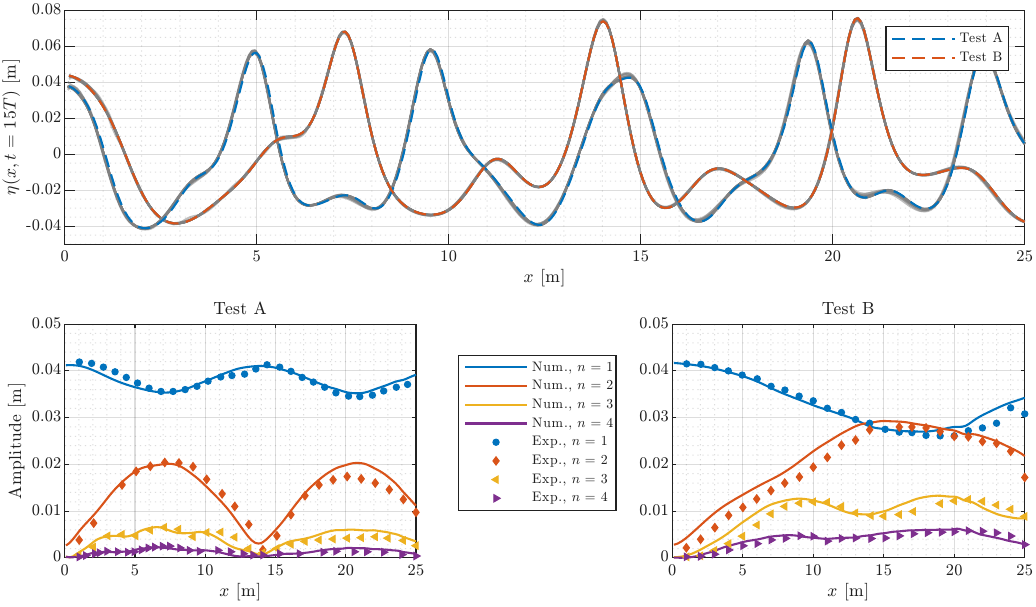}
    \caption{Regular wave generation on a flat bathymetry using a wave piston. Experimental data from \cite{chapalain1992observed} (Exp.) and numerical values from the presented model (Num.). Top: Free-surface elevation profiles for different resolutions at $t = 15T$ (full gray lines in the background), and the resolution chosen for the harmonic analysis ($p = 6$, $N_x=40$, and $N_z=2$) highlighted for Test A and Test B. Bottom left: Harmonic analysis for Test A. Bottom right: Same for Test B.}
    \label{fig:piston_regular_waves}
\end{figure}

A visual convergence study is performed by varying the following parameters: polynomial order, $p \in \{4,5,6\}$; horizontal resolution, $N_x \in \{40, 80, 160\}$; and vertical resolution, $N_z \in \{1, 2, 4\}$. As shown in Figure \ref{fig:piston_regular_waves} (top), all free-surface elevation profiles (full gray lines in the background) at $t=15T$ are visually indistinguishable. Among the solutions, we select a moderate resolution of $p=6$, $N_x=40$, and $N_z=2$ and perform a harmonic analysis at each position along the tank for $10T \leq t \leq 15T$ (i.e., once the wave field in the target domain is fully developed), similar to \eqref{eq:Fourier}, but without non-dimensionalization and considering only $n \in \{1,\ldots,4\}$. The results are then compared with the experimental harmonic results of \cite{chapalain1992observed} (digitized) in Figure \ref{fig:piston_regular_waves} (bottom left for Test A and bottom right for Test B). Overall, the growth of the harmonics shows reasonable agreement with the experimental data. However, visual discrepancies remain, possibly due to experimental uncertainties and to unresolved viscous dissipation from the side walls and bottom, which a two-dimensional FNPF model does not capture.

\subsubsection{Irregular waves on a shoaling beach}\label{sec:irregular}

For the next test, we consider the generation and shoaling of irregular waves on a beach, following the experiments of \cite{mase1993hybrid}. In the experimental wave flume, a piston-type wavemaker generates irregular waves over a constant depth of $h = 0.47~[\si{m}]$ up to $x = 10~[\si{m}]$, where the toe of a 1:20 slope is located. In the experiments, the slope continues up to the still water line. However, the present model does not include wave breaking, and most waves start breaking at depths below approximately $0.15~[\si{m}]$ \cite{shi2011funwave}. Hence, as in, e.g., \cite{engsigkarup2016stabilised}, we truncate the slope at $x = 15.6~[\si{m}]$, where $h = 0.19~[\si{m}]$, and continue with a flat shelf of length $4.4~[\si{m}]$ that serves as an absorption zone, giving a total length of $20~[\si{m}]$. We consider Case 2 in \cite{mase1993hybrid}, i.e., a Pierson-Moskowitz target spectrum with peak frequency $f_p = 1.0~[\si{Hz}]$. The surface elevation was measured at 12 wave gauges (WGs), of which we use the five gauges seaward of the truncation, i.e., WG1 at the toe ($x = 10~[\si{m}]$, $h = 0.47~[\si{m}]$) and WG2 to WG5 at $x = 12.4$, $13.4$, $14.4$, and $15.4~[\si{m}]$, where $h = 0.35$, $0.30$, $0.25$, and $0.20~[\si{m}]$, respectively. The records are available from the FUNWAVE-TVD repository \cite{shi2011funwave}. At WG1, the significant wave height is $H_{m0} = 0.065~[\si{m}]$, such that $k_p h \approx 2~[\text{-}]$ and $k_p H_{m0}/2 \approx 0.14~[\text{-}]$, i.e., intermediate water depth and steepness. The waves become increasingly nonlinear as they shoal, and nonlinear wave-wave interactions are already present over the constant-depth region before the toe. Hence, the measured surface elevation contains both free waves and bound sub- and superharmonics, which a first-order (linear) wavemaker signal cannot reproduce exactly; see, e.g., \cite{schaffer1996second}.

To the best of our knowledge, the piston motion used in the experiments is not available. Hence, we reconstruct it from the measured surface elevation at WG1 through an iterative calibration procedure in an auxiliary constant-depth wave tank, detailed in Appendix \ref{app:piston}. In short, linear wavemaker theory \cite{dean1991water} provides an initial guess, which is then corrected component-wise in the frequency domain until the simulated and measured surface elevations at WG1 agree. Note that this calibration is not part of the proposed model itself, and that improvements to the procedure may further improve the following results; we leave these for future work. Moreover, as WG1 is the calibration target, the comparison at WG1 serves as a consistency check (now including the slope), whereas WG2 to WG5 constitute the actual validation. The key point is that the present model can simulate irregular wave generation by a moving piston and subsequent shoaling on a sloping beach within the unfitted framework.

\begin{figure}[h]
    \centering
    \includegraphics[scale=0.9]{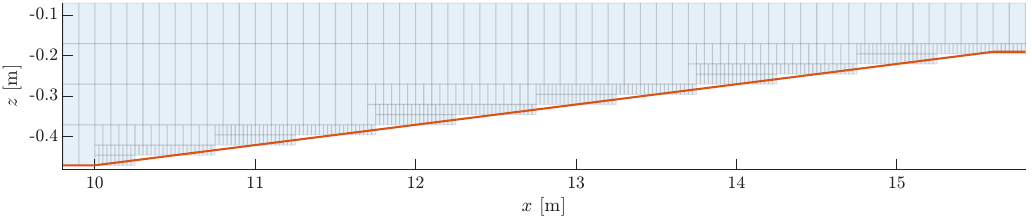}
    \caption{Mesh with non-conformal elements for irregular wave generation and shoaling on a 1:20 slope.}
    \label{fig:irregular_waves_mesh}
\end{figure}

Given the calibrated piston signal, we use the same resolution as in the calibration procedure, namely $N_x = 200$, $N_z = 4$, and $p = 5$, which was found to give converged results. To keep the surrogate domain inside the dynamic fluid domain (moving free surface and piston), the background mesh is placed in $0.05 \leq x \leq 20~[\si{m}]$ and $-0.47 \leq z \leq -0.07~[\si{m}]$, where the shifts are based on the maximum piston displacement and the minimum measured free-surface elevation, respectively. The slope is embedded in the unfitted background mesh, and the elements along the slope are refined using non-conforming elements, as depicted in Figure \ref{fig:irregular_waves_mesh}. The time step is $\Delta t = T_p/200$, where $T_p = 1/f_p = 1~[\si{s}]$, and hyperviscosity with parameters $(m,\gamma) = (3,1)$ was needed for numerical stabilization. The simulation is run for $200~[\si{s}]$, where the piston signal is ramped up over the first $10~[\si{s}]$ using \eqref{eq:ramp}. Since the phases of the piston signal are referenced to the start of the measured record, the simulation time and the record time coincide, and no time shift is applied in the comparison.

\begin{figure}[h]
    \centering
    \includegraphics[scale=0.9]{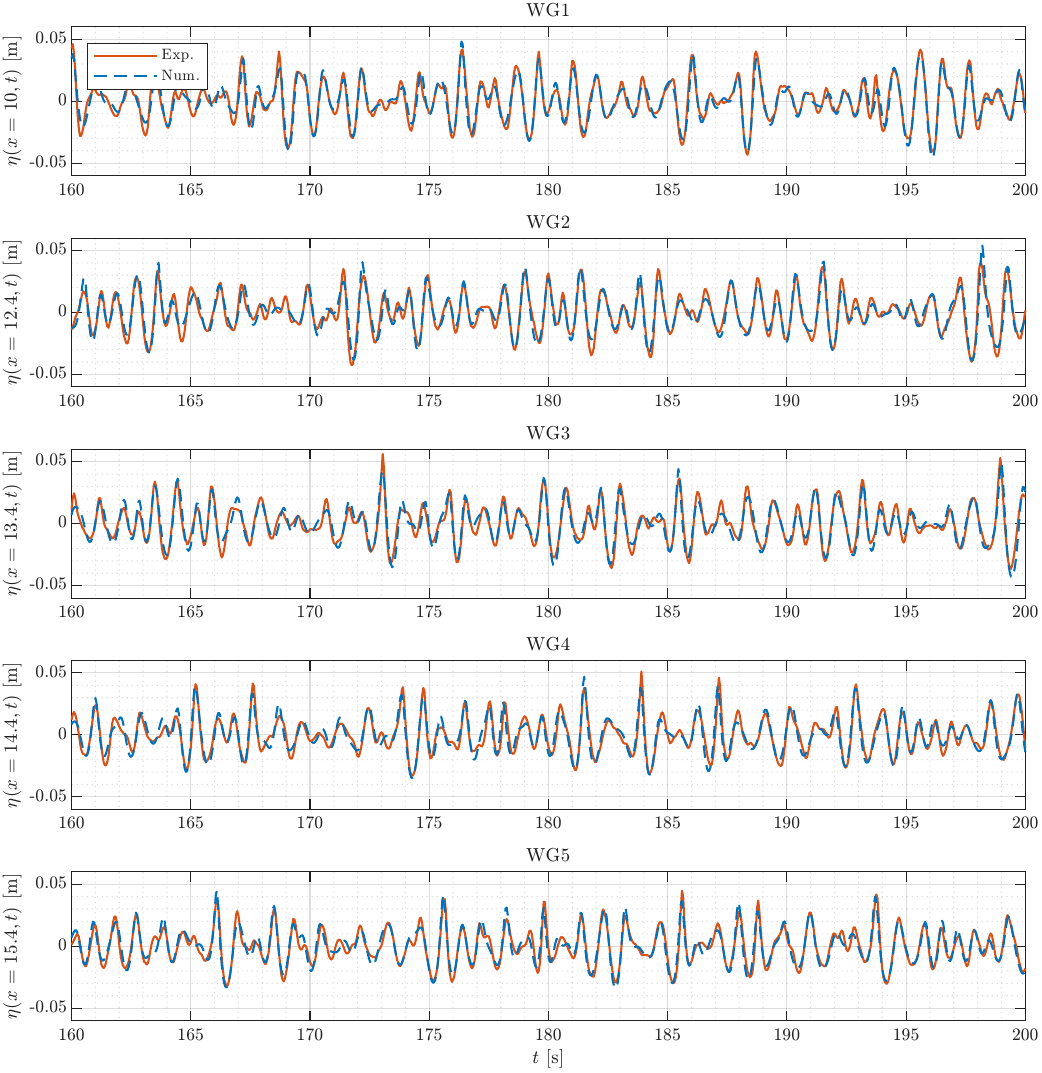}
    \caption{Irregular wave generation from a moving piston and shoaling on a 1:20 slope. Experimental data from \cite{mase1993hybrid} (Exp.) and numerical values from the presented model (Num.). From top to bottom: Wave gauges WG1 to WG5, respectively, showing the free-surface elevation for $160 \leq t \leq 200~[\si{s}]$.}
    \label{fig:irregular_gauges}
\end{figure}

The results are shown in Figure \ref{fig:irregular_gauges} for $160 \leq t \leq 200~[\si{s}]$ at WG1 to WG5. In general, we observe good agreement with the experimental data, and the nonlinear wave transformation during shoaling is well captured by the present model. Some discrepancies are observed, which may be attributed to the calibration procedure, the slope truncation, and the absence of viscous effects in the model. Overall, the present model simulates irregular wave generation and shoaling on a sloping beach with reasonable accuracy.

\subsection{Forced heave of a surface-piercing barge}\label{sec:barge}

As the final numerical experiment, we consider a surface-piercing barge undergoing forced heave motion and compare it with the fully nonlinear numerical results of \cite{tong2021adaptive} and the experiments of \cite{tasai1976nonlinear}. The barge has a Lewis-form cross section with beam $B = 0.18~[\si{m}]$, draft $d = B/2$, and area coefficient $\sigma = S/(Bd) = 0.989~[\text{-}]$, where $S$ is the mean submerged cross-sectional area. Following \cite{tong2021adaptive}, we consider the nondimensional frequencies $\xi_B = \omega^2 B/(2g) \in \{0.25, 0.5, 0.75, 1.0, 1.2, 1.5, 1.75, 2.0\}~[\text{-}]$, where $\omega$ is the angular frequency, corresponding to deep-water wavelengths $0.28 \leq L \leq 2.26~[\si{m}]$ and periods $0.43 \leq T \leq 1.20~[\si{s}]$. The domain has a length $10L$, with the barge at the center and absorption zones of length $2L$ at both ends, and a constant depth of $h = 16B$, i.e., deep water for all frequencies. The barge is moved vertically as $\mathrm{p}_z(t) = \eta_a\, r(t) \sin(\omega t)$, measured from its mean position, with a heave amplitude $\eta_a/d = 0.222~[\text{-}]$ and the ramp function in \eqref{eq:ramp} with $T_r = 4T$. Each simulation is run for $10T$ with $\Delta t = T/100$.

To separate the sources of nonlinearity, we consider three formulations: i) \textit{linear}, i.e., linearized free-surface conditions and body boundary condition and pressure integration at the mean position of the barge using the linearized pressure; ii) \textit{mixed}, i.e., linearized free-surface conditions, but body boundary condition and pressure integration (using \eqref{eq:pressure}) at the instantaneous position of the barge; and iii) \textit{fully nonlinear}. Hyperviscosity, $(m,\gamma) = (3,1)$, was only needed for iii). Based on numerical studies, the top of the background mesh is shifted down by $0.015~[\si{m}]$, such that the background mesh spans $-16B \leq z \leq -0.015~[\si{m}]$. Based on visual convergence of the force signals, we use $p = 4$ and the mesh shown in Figure \ref{fig:barge_mesh} in Appendix \ref{app:barge_mesh}, with approximately 40 to 60 surrogate boundary elements around the barge at any point in time.

\begin{figure}[h]
    \centering
    \includegraphics[scale=0.9]{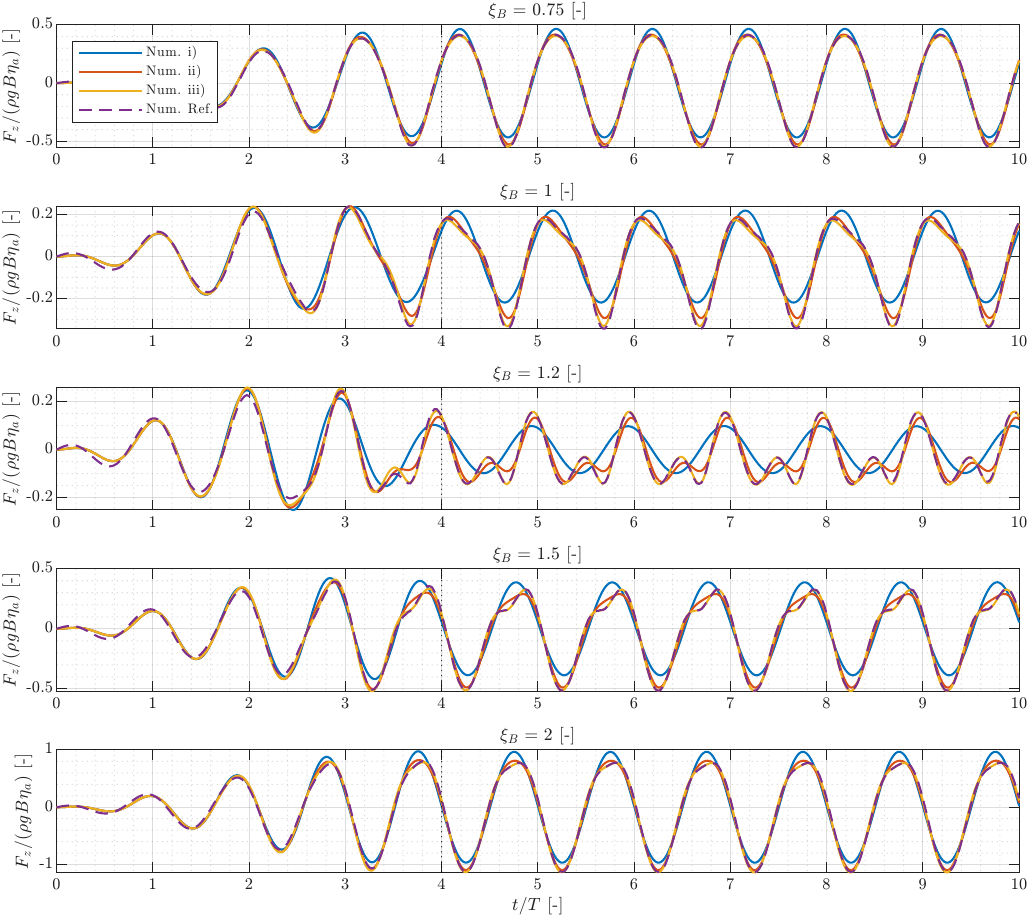}
    \caption{Normalized vertical force (excluding the static buoyancy force) on a surface-piercing barge in forced heave for $\xi_B \in \{0.75, 1.0, 1.2, 1.5, 2.0\}$ (top to bottom) using the linear (i), mixed (ii), and fully nonlinear (iii) formulations, compared with \cite{tong2021adaptive} (Num. Ref.). The dotted vertical line marks the end of the ramp-up, $T_r = 4T$.}
    \label{fig:barge_force_signal}
\end{figure}

The vertical force signals, $F_z(t)$, excluding the static buoyancy force, are shown in Figure \ref{fig:barge_force_signal}. Formulation iii) is visually indistinguishable from the reference solution of \cite{tong2021adaptive} for all frequencies, whereas the linear formulation i) deviates in amplitude for $\xi_B \geq 1$. The differences are most pronounced at $\xi_B = 1.2$, where the first-order force is small and the second-order contribution results in a double-peaked signal, which only ii) and iii) capture, with ii) underestimating it.

\begin{figure}[h]
    \centering
    \includegraphics[scale=0.9]{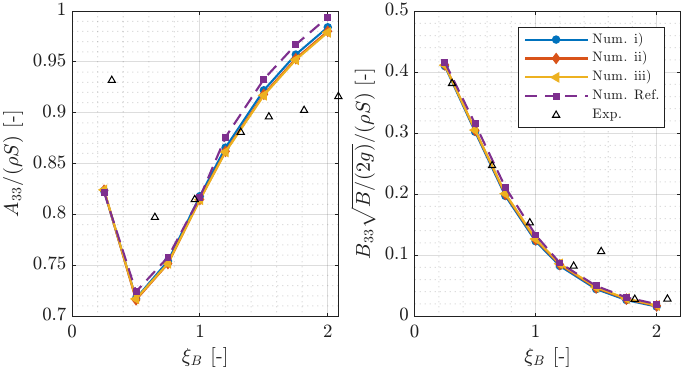}
    \caption{Normalized heave added mass (left) and damping (right) coefficients versus $\xi_B$ for formulations i)--iii), compared with \cite{tong2021adaptive} (Num. Ref.) and the experiments of \cite{tasai1976nonlinear} (Exp.).}
    \label{fig:barge_added_mass_and_damping}
\end{figure}

The force signals are decomposed by a least-squares fit over the last four periods ($6T \leq t \leq 10T$) as
\begin{equation}\label{eq:barge_Fourier}
    F_z(t) = a_0 + \sum_{n = 1}^{3} \big( a_n \cos(n\omega t) + b_n \sin(n\omega t) \big),
\end{equation}
with harmonic amplitudes $|F^{(n)}| = \sqrt{a_n^2 + b_n^2}$. Writing the first-order force as $-A_{33} \mathrm{a}_z - B_{33} \mathrm{v}_z - C_{33} \mathrm{p}_z$, with the hydrostatic restoring coefficient $C_{33} = \rho g B$, the added mass and damping coefficients are
\begin{equation}\label{eq:barge_coefficients}
    A_{33} = \frac{b_1 + C_{33}\eta_a}{\omega^2 \eta_a}, \qquad B_{33} = -\frac{a_1}{\omega \eta_a}.
\end{equation}
As shown in Figure \ref{fig:barge_added_mass_and_damping}, all three formulations give nearly identical $A_{33}$ and $B_{33}$, as expected for first-order quantities, in very good agreement with \cite{tong2021adaptive} and capturing the trends of the (scattered) experimental data.

\begin{figure}[h]
    \centering
    \includegraphics[scale=0.9]{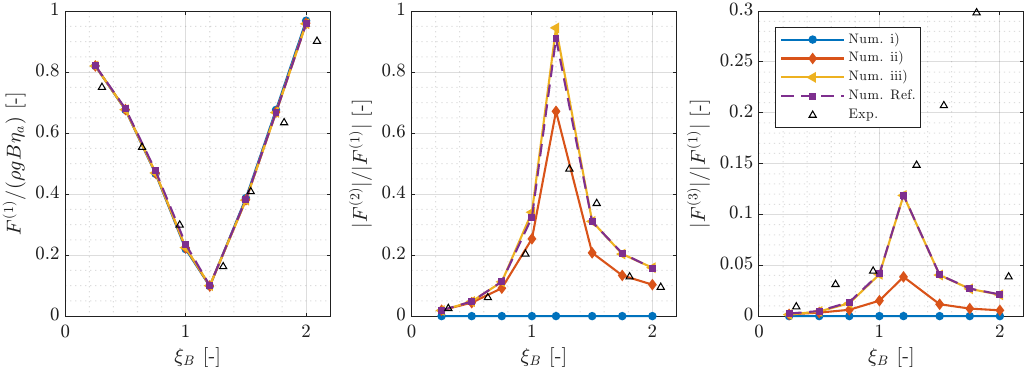}
    \caption{Harmonic analysis of the vertical force versus $\xi_B$. Left: Normalized first-order amplitude. Middle and right: Ratios of the second- and third-order to the first-order amplitudes. Formulations i)--iii) are compared with \cite{tong2021adaptive} (Num. Ref.) and the experiments of \cite{tasai1976nonlinear} (Exp.).}
    \label{fig:barge_force_harmonics}
\end{figure}

Finally, the harmonic amplitudes are shown in Figure \ref{fig:barge_force_harmonics}. The first-order force agrees well with the reference and the experiments for all formulations, including the minimum at $\xi_B \approx 1.2$, where the hydrodynamic and hydrostatic contributions nearly cancel. For the higher-order ratios, i) gives no contribution by construction, ii) underestimates them, and iii) agrees very well with the reference. The discrepancies in the experiments on higher-order ratios were also reported in \cite{tong2021adaptive}, where the experimental uncertainty, particularly for third-order forces, was noted. Hence, both body and free-surface nonlinearities must be accounted for to capture the higher-order force components.

Lastly, as the flat bottom of the barge is aligned with the background mesh, entire rows of elements are switched on or off at once for ii) and iii). On coarser meshes, this causes small spikes in the force signals, despite the Lagrangian acceleration potential, which vanish with mesh refinement. Moreover, in the study of \cite{mortensen2021simulation} on a similar case with a moving barge, the meshing updates were more challenging.
\section{Conclusion}\label{sec:conclusion}

In this paper, we have extended the high-order unfitted computational framework of \cite{visbech2026high} from pure wave propagation to fully nonlinear wave-structure interaction. The framework's key feature remains the polynomial-corrected shifted boundary approximation on unfitted spectral elements, which allows the free surface, the bathymetry, and fixed or forced, fully or partially submerged structures to be embedded onto a simple Cartesian background mesh without re-meshing. We described the continuous mathematical model, followed by the numerical discretization, with emphasis on the methodological extensions compared with \cite{visbech2026high}, namely: i) non-conformal local mesh refinement via Nitsche mortaring, ii) element selection of the unfitted domain based on a volume fraction criterion, and iii) smooth force computations through a Lagrangian acceleration potential, avoiding the spurious oscillations that arise from finite differences in time as elements are switched on and off.

Subsequently, a series of numerical verification and validation tests was presented. First, the non-conformal implementation was shown to retain the expected $\mathcal{O}(h^{p+1})$ convergence rate. Next, for a cylinder in an infinite domain, a numerical study of the volume fraction criterion indicated that $\lambda \approx 0.5$ is favorable for structure boundaries, also for high-order basis functions, whereas $\lambda = 0$ is retained for the free surface for reasons of numerical stability. For the moving cylinder, the acceleration potential reduced spurious oscillations in the force signal and its time derivatives compared with finite differences. Then, the model was validated against experiments on solitary-wave interactions with a fixed, fully submerged cylinder, showing good agreement up to the crest, after which the omission of viscous drag and lift contributions became evident. For a fully submerged cylinder undergoing large-amplitude forced motions, the force harmonics agreed well with semi-analytical results. Moreover, regular and irregular waves were generated by a moving wave piston, including the shoaling of irregular waves on a beach. Lastly, for a surface-piercing barge in forced heave, the added mass and damping coefficients and the higher-order force harmonics agreed well with fully nonlinear reference results, and it was shown that both body and free-surface nonlinearities must be accounted for to capture the higher-order force components. 

In \cite{visbech2026high}, the inclusion of submerged structures and the need for geometric adaptivity across different length scales were highlighted as the next steps for the unfitted wave model. With the present work, both have been addressed.

An open question remains regarding the instability observed when elements above the free surface are included in the surrogate domain, i.e., $\lambda > 0$. As shown for structural boundaries, such element selections can be favorable in terms of accuracy but may suffer from increased mesh-size dependence. Understanding and remedying this instability, e.g., through the boundary mapping, the polynomial correction, or stabilization of the free-surface equations, could further improve the accuracy and robustness of the free-surface treatment.

\section*{Acknowledgments}
The research was carried out at the Technical University of Denmark (DTU) in the Department of Applied Mathematics and Computer Science (Compute), with computational resources provided by the DTU Computing Center (DCC). Parts of the research were carried out during JV's research stay at Inria and the University of Bordeaux, in the team CARDAMOM of which MR is also a member.
The authors would like to thank Associate Professor Francesco Aristodemo for providing the experimental dataset used to study the interaction of solitary waves with the fixed, fully submerged cylinder.

\section*{Declarations}
The authors declare no potential conflicts of interest with respect to the research, authorship, and/or publication of this article. Generative AI was used solely to improve the grammar, spelling, and readability of this manuscript. The authors reviewed and edited all AI-assisted suggestions and take full responsibility for the final content.

\section*{Funding}
This work contributes to the activities of JV's PhD project, ``New Advanced Simulation Techniques for Wave Energy Converters'', which is fully funded by DTU Compute.

\section*{CRediT author contribution statement}
\textbf{JV}: Conceptualization, Methodology, Software, Validation, Formal analysis, Investigation, Visualization, Writing -- original draft. \textbf{APEK}, \textbf{HBB}, and \textbf{MR}: Conceptualization, Methodology, Supervision, Writing -- review \& editing.

\section*{Data availability}
The data supporting the findings of this study are available from the corresponding author upon reasonable request. 
Moreover, a GitHub repository containing i) the final piston signal and ii) the computed wave elevation data for the irregular wave generation and shoaling on a 1:20 slope is available at \url{https://github.com/JensVisbech/MaseKirby1992Case2PistonSignal}.

\bibliographystyle{SageH}
\bibliography{references.bib}  

\newpage

\appendix

\section*{Appendix}

\section{Cylinder in infinite domain: \emph{h}-convergence study at \emph{t = 0} with different element selections}\label{app:lambda_vary_h_convergence}

\begin{figure}[h]
    \centering
    \includegraphics[scale=0.90]{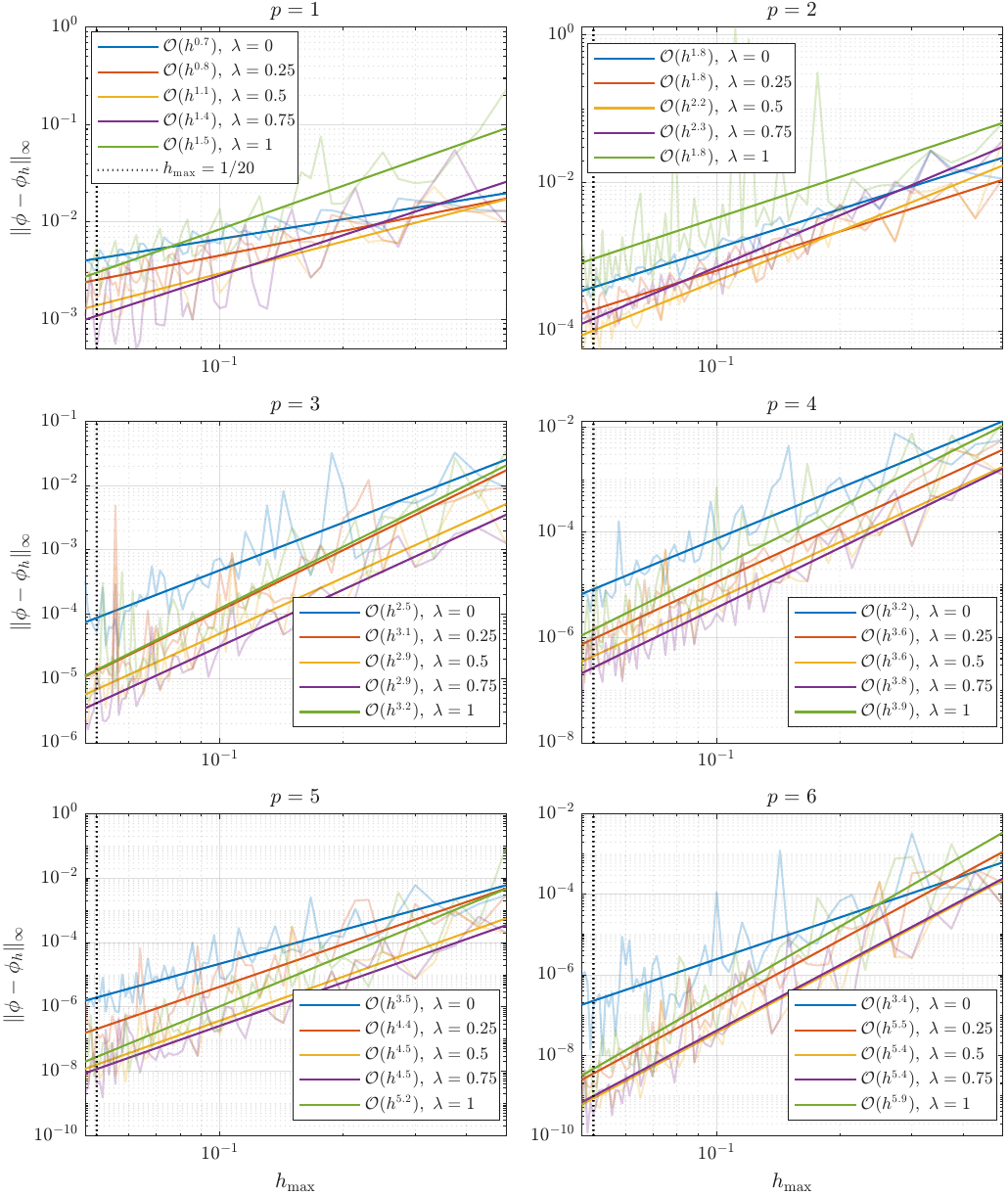}
    \caption{$h$-convergence study of the cylinder in an infinite domain at $t=0$ for $p \in \{1,\ldots,6\}$ under successive mesh refinement with selected values of $\lambda \in \{0,0.25,\ldots,1\}$. Transparent lines: all mesh-dependent errors. Non-transparent lines: linear fit estimation of the convergence rate.}
    \label{fig:lambda_vary_h_convergence}
\end{figure}

\newpage

\section{Piston calibration from the measured surface elevation}\label{app:piston}

\subsection{Calibration setup}

In this appendix, we present how the piston signal used in Section \ref{sec:irregular} is obtained from the surface elevation measured at the first wave gauge, WG1, in Case 2 of the experiments of \cite{mase1993hybrid}, available from the FUNWAVE-TVD repository \cite{shi2011funwave}. The piston has its mean position at $x_0 = 0~[\si{m}]$, and WG1 is located at $x_1 = 10~[\si{m}]$, i.e., at the toe of the slope. For the calibration, we remove the slope and consider an auxiliary wave tank of constant depth $h = 0.47~[\si{m}]$ and length $15~[\si{m}]$, where the last $5~[\si{m}]$ ($10 \leq x \leq 15~[\si{m}]$) are used as an absorption zone. The relaxation function ensures that the solution remains unaffected at the start of the zone, i.e., at WG1. Otherwise, the unfitted wave tank is set up as in Section \ref{sec:regular_wave_flat_bed}. We use element sizes of $h_x \approx h_z \approx 0.1~[\si{m}]$, i.e., $N_x = 150$ and $N_z = 4$, with $p = 5$, which was verified to give converged results (omitted for brevity). Based on the maximum piston displacement and the minimum measured free-surface elevation at WG1, the background mesh is shifted by $0.05~[\si{m}]$ horizontally and $0.07~[\si{m}]$ vertically, i.e., it spans $0.05 \leq x \leq 15~[\si{m}]$ and $-0.47 \leq z \leq -0.07~[\si{m}]$. The time step is $\Delta t = T_p/200$ with $T_p = 1/f_p = 1~[\si{s}]$, and hyperviscosity is added with parameters $(m,\gamma) = (3,1)$.

\subsection{Calibration procedure}

The calibration procedure consists of the following steps.
\begin{enumerate}
    \item[Step 1)] \textit{Target signal and calibration band.} We consider the first $N = 4096$ samples of the mean-free record at WG1, $\eta_{1}(t_j)$, with $t_j = j\Delta t_s$ for $j = 0, \ldots, N-1$, where $\Delta t_s = 0.05~[\si{s}]$ is the sampling interval of the measurements. The record is decomposed by the discrete Fourier transform as
    \begin{equation}
        \hat\eta_m = \frac{1}{N}\sum_{j=0}^{N-1} \eta_{1}(t_j)\,e^{-\mathrm{i}2\pi m j/N},
    \end{equation}
    with angular frequencies $\omega_m = 2\pi m/T_w$, frequencies $f_m = m/T_w$, and $T_w = N\Delta t_s = 204.8~[\si{s}]$. From this, we define the complex target amplitudes at WG1 as $\hat B_m = 2\hat\eta_m = a_m e^{\mathrm{i}\theta_m}$, with $a_m = 2|\hat\eta_m|$ and $\theta_m = \arg \hat\eta_m$. As seen from the spectrum in Figure \ref{fig:irregular_bands}, the energy is concentrated in the band $0.5 \leq f \leq 2.0~[\si{Hz}]$, which contains about $97.3~[\%]$ of the variance. We use this band for the calibration and denote it by $\mathcal{S} = \{m : 0.5 \leq f_m \leq 2.0~[\si{Hz}]\}$, containing 307 components, such that the band-passed target signal reads
    \begin{equation}\label{eq:app_fft}
        \eta_{1}^{\mathcal{S}}(t) = \sum_{m\in\mathcal{S}} a_m \cos(\omega_m t + \theta_m).
    \end{equation}
    Components outside $\mathcal{S}$ are not controlled by the calibration.

    \begin{figure}[h]
        \centering
        \includegraphics[scale=0.85]{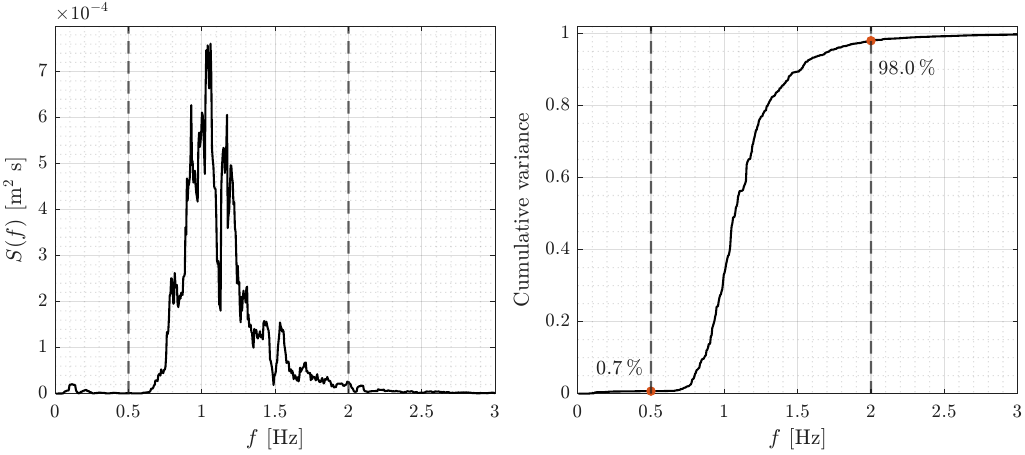}
        \caption{Spectrum of the measured surface elevation at WG1 (left) and the cumulative variance (right). The dashed lines and the shaded area mark the calibration band (0.5--2.0~Hz). For the plot, the spectrum is smoothed by a moving average over nine frequency bins, i.e., a bandwidth of $9/T_w \approx 0.044~[\si{Hz}]$.}
        \label{fig:irregular_bands}
    \end{figure}

    \item[Step 2)] \textit{Linear initial guess.} Each component is treated as a linear progressive wave satisfying the dispersion relation $\omega_m^2 = g k_m \tanh(k_m h)$. Neglecting the evanescent near-field modes, which is justified at WG1 as $x_1 - x_0 \gg h$, a piston motion $A\sin(\omega t + \psi)$ generates, according to linear wavemaker theory \cite{dean1991water}, the surface elevation
    \begin{equation}\label{eq:app_biesel}
        \eta(x,t) = c(kh)\,A \cos\big(\omega t - k(x - x_0) + \psi\big), \quad
        c(kh) = \frac{4\sinh^2 kh}{2kh + \sinh 2kh},
    \end{equation}
    where $c(kh)$ is the piston transfer function. Matching \eqref{eq:app_biesel} with \eqref{eq:app_fft} at $x = x_1$ for each component gives the complex piston amplitudes of the initial guess as
    \begin{equation}
        Z_m^{(0)} = A_m e^{\mathrm{i}\psi_m}, \qquad
        A_m = \frac{a_m}{c(k_m h)}, \quad \psi_m = \theta_m + k_m (x_1 - x_0),
    \end{equation}
    where $A_m$ is the piston amplitude and $\psi_m$ the phase of the $m$th component. Hereafter, $Z_m^{(i)}$ denotes the complex piston amplitudes in the $i$th iteration.

    \item[Step 3)] \textit{Piston motion.} The piston displacement and its time derivative are evaluated as
    \begin{equation}
        X^{(i)}(t) = \operatorname{Im}\sum_{m\in\mathcal{S}} Z_m^{(i)} e^{\mathrm{i}\omega_m t}, \qquad
        \partial_t X^{(i)}(t) = \operatorname{Re}\sum_{m\in\mathcal{S}} \omega_m Z_m^{(i)} e^{\mathrm{i}\omega_m t},
    \end{equation}
    and ramped up by the quintic smoothstep function, $r(t)$, in \eqref{eq:ramp} with $T_r = 10~[\si{s}]$, such that the horizontal position and velocity of the piston face read
    \begin{equation}
        \mathrm{p}_x(t) = x_0 + r(t)\,X^{(i)}(t), \qquad
        \mathrm{v}_x(t) = r(t)\,\partial_t X^{(i)}(t) + \partial_t r(t)\,X^{(i)}(t),
    \end{equation}
    with the acceleration, $\mathrm{a}_x(t) = \partial_t \mathrm{v}_x(t)$, obtained similarly. Note that $X^{(i)}(t)$ is $T_w$-periodic, as all $\omega_m$ are integer multiples of $2\pi/T_w$.

    \item[Step 4)] \textit{Simulation and analysis.} The piston motion is applied in the calibration tank, and the surface elevation at WG1, $\eta^{(i)}(t)$, is recorded. As the forcing is $T_w$-periodic, the response at WG1 becomes $T_w$-periodic once the transients have passed, and its complex amplitudes are computed as
    \begin{equation}
        B_m^{(i)} = \frac{2}{T_w} \int_{T_s}^{T_s + T_w} \eta^{(i)}(t)\, e^{-\mathrm{i}\omega_m t}\, dt, \quad m \in \mathcal{S}.
    \end{equation}
    For a $T_w$-periodic response, $B_m^{(i)}$ is independent of $T_s$, and its phases are referenced to the same time origin as $\hat B_m$, such that the two are directly comparable. The start time, $T_s$, must exceed the ramp-up time plus the travel time of the slowest component from the piston to WG1. Here, this is the highest frequency, $f = 2.0~[\si{Hz}]$, with a group velocity of approximately $0.39~[\si{m/s}]$, i.e., a travel time of approximately $26~[\si{s}]$. We use $T_s = 40~[\si{s}]$, such that each simulation spans $T_s + T_w \approx 245~[\si{s}]$.

    \item[Step 5)] \textit{Error.} The relative error of the complex amplitudes at WG1 is defined as
    \begin{equation}
        \varepsilon^{(i)} = \Big(\frac{\sum_{m\in\mathcal{S}} |B_m^{(i)} - \hat B_m|^2}{\sum_{m\in\mathcal{S}} |\hat B_m|^2} \Big)^{1/2},
    \end{equation}
    which, as both $B_m^{(i)}$ and $\hat B_m$ are complex, contains both amplitude and phase errors.

    \item[Step 6)] \textit{Update.} After the linear initial guess ($i = 0$), a one-time phase correction is applied as
    \begin{equation}\label{eq:app_phase}
        Z_m^{(1)} = Z_m^{(0)}\, e^{\mathrm{i}\arg(\hat B_m / B_m^{(0)})}.
    \end{equation}
    For $i \geq 1$, the piston amplitudes are updated component-wise as
    \begin{equation}\label{eq:app_update}
        Z_m^{(i+1)} = Z_m^{(i)}\Big[1 + \beta\Big(\frac{\hat B_m}{B_m^{(i)}} - 1\Big)\Big],
    \end{equation}
    where $\beta = 0.5$ is a relaxation factor. The update in \eqref{eq:app_update} assumes a component-wise linear transfer from the piston to WG1, i.e., $B_m \approx H_m Z_m$, in which case $\beta = 1$ gives the exact correction. As this neglects nonlinear interactions between components, relaxation is used, and $\beta = 0.5$ was found to provide a good balance between convergence speed and stability. The separate phase correction in \eqref{eq:app_phase} is motivated by the observation that the discrepancies after the linear initial guess are mainly due to phase errors (only about $4~[\%]$ of the error variance is due to amplitude errors), in particular for components above $f \approx 1.3~[\si{Hz}]$. We attribute this mainly to nonlinear amplitude dispersion, which is not accounted for by linear wavemaker theory. For a large phase error, $\Delta_m = \arg(\hat B_m/B_m^{(i)})$, the relaxed update in \eqref{eq:app_update} multiplies $Z_m^{(i)}$ by $1 + \beta(e^{\mathrm{i}\Delta_m} - 1)$, whose magnitude tends to zero as $\Delta_m \to \pi$ for $\beta = 0.5$, i.e., the amplitudes collapse rather than the phases being corrected. The phase correction in \eqref{eq:app_phase} removes this issue, after which the remaining errors are small enough for \eqref{eq:app_update} to converge.

    \item[Step 7)] \textit{Termination.} Steps 3 to 6 are repeated while monitoring $\varepsilon^{(i)}$. The stopping criterion is up to the user; here, we performed five iterations and selected the piston signal yielding the lowest error.
\end{enumerate}

\subsection{Calibration results}

\begin{figure}[h]
    \centering
    \includegraphics[scale=0.85]{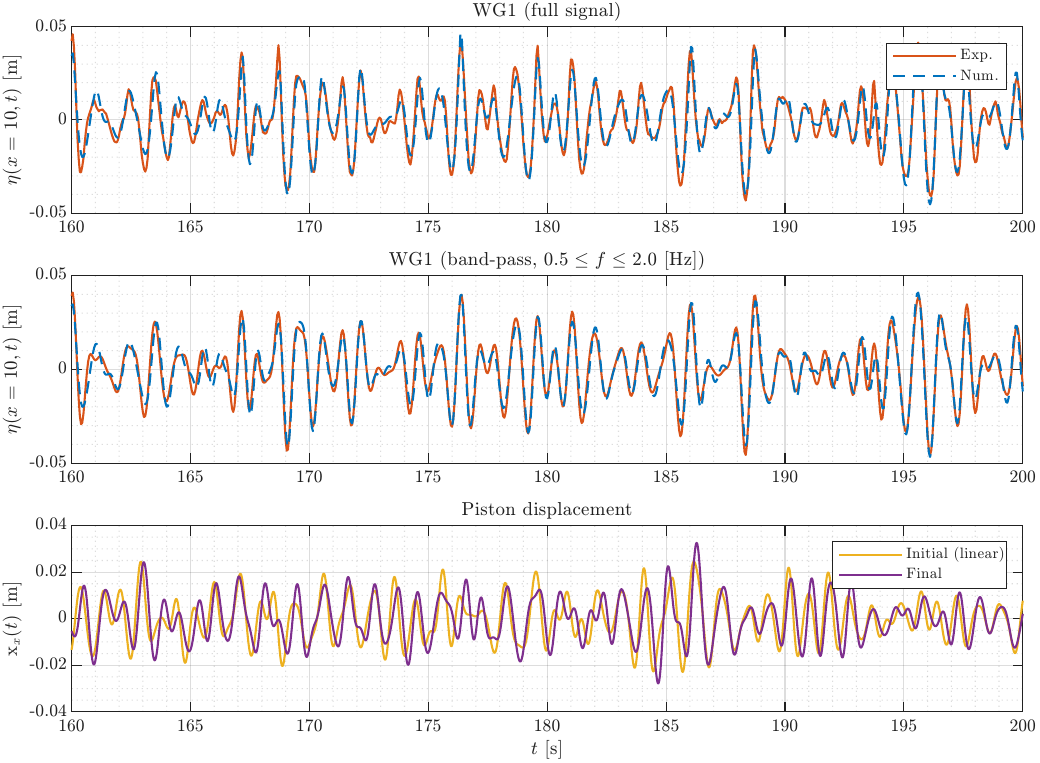}
    \caption{Outcome of the calibration procedure. Top: Surface elevation at WG1 (full signal) for the measurement from \cite{mase1993hybrid} (Exp.) and the numerical simulation using the proposed method (Num.). Middle: The corresponding band-passed surface elevation (0.5 to 2.0~[Hz]). Bottom: Piston displacement, $\mathrm{p}_x(t) - x_0$, for the initial (linear) signal and the final signal.}
    \label{fig:irregular_calibration}
\end{figure}

The outcome of the calibration procedure is shown in Figure \ref{fig:irregular_calibration}. The error decreased from $\varepsilon^{(0)} = 0.853$ for the linear initial guess to $\varepsilon = 0.321$ for the selected signal. The final signal reproduces the measured surface elevation at WG1 reasonably well, yet not perfectly. Moreover, the calibrated piston displacement differs noticeably from the linear initial guess, underlining the importance of nonlinear effects.

\subsection{Remarks on the calibration procedure}

\begin{enumerate}
    \item[i)] \textit{Component-wise linearity.} The update in \eqref{eq:app_update} treats each component independently and thus neglects the nonlinear coupling between components, e.g., bound sub- and superharmonics and the spurious free harmonics generated by a first-order wavemaker signal \cite{schaffer1996second}. A second-order wavemaker theory could provide a better initial guess.
    \item[ii)] \textit{Calibration band.} Components outside $\mathcal{S}$ (about $2.7~[\%]$ of the variance at WG1) are not controlled, and in particular low-frequency components may affect the comparison at the shoaling gauges.
    \item[iii)] \textit{Removal of the slope.} The calibration tank does not include the slope and thus neither any waves reflected from the beach in the experiments. We expect this effect to be small at WG1, yet it may contribute to the remaining discrepancies.
\end{enumerate}

\newpage

\section{Mesh used for the heaving barge}\label{app:barge_mesh}

\begin{figure}[h]
    \centering
    \includegraphics[scale=0.90]{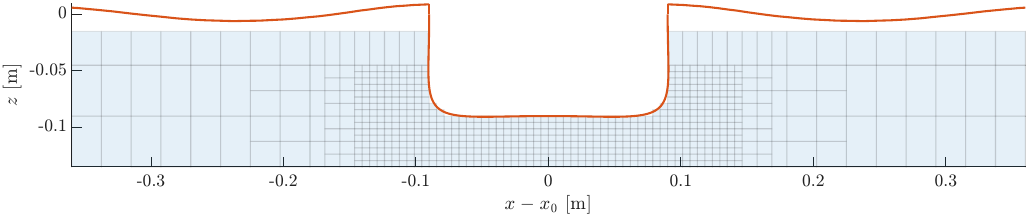}
    \caption{Zoom-in of the unfitted computational domain around the barge in Section \ref{sec:barge} at an arbitrary time instant, with the true boundaries in red. The top of the background mesh is set $0.015~[\si{m}]$ below the still-water level.}
    \label{fig:barge_mesh}
\end{figure}

\end{document}